\documentclass[11pt,reqno]{amsart}
\usepackage[T1]{fontenc}
\usepackage{lmodern}
\usepackage{amsmath,amssymb,amsthm,mathtools}
\usepackage[letterpaper,margin=1in]{geometry}
\usepackage[expansion=false]{microtype}
\usepackage{enumitem}
\usepackage{xcolor}
\usepackage[colorlinks=true,linkcolor=blue!55!black,citecolor=blue!55!black,urlcolor=blue!55!black]{hyperref}
\hypersetup{
  pdftitle={Hall's ray and level sets in weighted Lagrange spectra},
  pdfauthor={Yuming Wei and Bohan Yang},
  pdfkeywords={Lagrange spectrum, Hall's ray, weighted Diophantine approximation, best approximations, Hausdorff dimension}
}
\numberwithin{equation}{section}
\newtheorem{theorem}{Theorem}[section]
\newtheorem{lemma}[theorem]{Lemma}
\newtheorem{proposition}[theorem]{Proposition}
\theoremstyle{remark}
\newtheorem{remark}[theorem]{Remark}
\newcommand{\R}{\mathbb R}
\newcommand{\Z}{\mathbb Z}
\newcommand{\N}{\mathbb N}
\newcommand{\K}{\mathcal K}
\newcommand{\Q}{\mathcal Q}
\newcommand{\wt}{\mathbf w}
\DeclareMathOperator{\covol}{covol}
\DeclareMathOperator{\dimH}{dim_{H}}
\DeclareMathOperator{\SL}{SL}
\DeclareMathOperator{\vol}{vol}
\DeclareMathOperator{\diam}{diam}
\setlist{topsep=4pt plus 2pt minus 1pt,itemsep=2pt plus 1pt minus 0.5pt}
\allowdisplaybreaks[1]
\begin{document}
\title{Hall's ray and level sets in weighted Lagrange spectra}

\author{Yuming Wei}
\address{Morningside Center of Mathematics, Chinese Academy of Sciences,
No.~55, Zhongguancun East Road, Beijing 100190, China}
\email{weiyuming@amss.ac.cn}

\author{Bohan Yang}
\address{Shanghai Institute for Mathematics and Interdisciplinary Sciences,
Block A, International Innovation Plaza, 657 Songhu Road,
Yangpu District, Shanghai 200433, China}
\address{Research Institute of Intelligent Complex Systems, Fudan University,
220 Handan Road, Yangpu District, Shanghai 200433, China}
\email{bhyang@simis.cn}
\date{}

\begin{abstract}
We prove that in every dimension $d\ge 2$, the weighted simultaneous Lagrange spectrum contains a Hall's ray for every choice of weights and every norm. More precisely, for every sufficiently small $c>0$, the set of points realizing the spectral value $1/c$ has Hausdorff dimension at least $d-C/\log(1/c)$, where $C$ depends only on the weights.
\end{abstract}
\maketitle

\section{Introduction}
The classical Lagrange spectrum consists of the finite values of
\[
 L(\alpha)=\bigl(\liminf_{q\to\infty}q\min_{p\in\Z}|q\alpha-p|\bigr)^{-1}
\]
as $\alpha$ ranges over $\R\setminus\mathbb Q$ and $q$ runs through the positive integers.
Hall's theorem~\cite{Hall} on sums of continued fractions implies that the classical Lagrange spectrum contains a half-line, now known as \emph{Hall's ray}. Freiman~\cite{Freiman} determined the left endpoint of the maximal such half-line. In answering a question of Bugeaud~\cite[Problem~4]{Bugeaud} on exact approximation, Moreira~\cite[Theorem~2]{Moreira} showed that
\[
 \lim_{t\to\infty}\dimH L^{-1}(t)=1.
\]
In this paper, we prove higher-dimensional analogues of Hall's existence theorem and Moreira's dimension limit for weighted simultaneous approximation with respect to an arbitrary norm.

Fix $d\ge2$ and positive weights $\wt=(w_1,\ldots,w_d)$ satisfying
\[
 w_1\ge\cdots\ge w_d>0 \quad\text{and}\quad \sum_{i=1}^d w_i=1.
\]
For $s>0$, set $D_s=\operatorname{diag}(s^{w_1},\ldots,s^{w_d})$, so that $\det D_s=s$. Let $\|\cdot\|$ be any norm on $\R^d$ and let $K$ be its closed unit ball. Write $\N=\{1,2,\ldots\}$. For $x\in\R^d$, define the \emph{weighted simultaneous approximation constant}
\[
 \mu(x)=\inf\bigl\{c>0:\|D_{q/c}(qx-p)\|\le1\text{ for infinitely many }(p,q)\in\Z^d\times\N\bigr\}
\]
and the associated \emph{weighted Lagrange spectrum}
\[
 \mathcal L=\bigl\{\mu(x)^{-1}:x\in\R^d\setminus\mathbb Q^d,\ \mu(x)>0\bigr\}.
\]
In the unweighted case $\wt=(1/d,\ldots,1/d)$, $D_s=s^{1/d}I_d$ and
\[
\mu(x)=\liminf_{q\to\infty}\min_{p\in\Z^d}q\|qx-p\|^d.
\]
For the supremum norm, the condition $\|D_{q/c}(qx-p)\|_\infty\le1$ takes the usual weighted form
\[
 |qx_i-p_i|\le(c/q)^{w_i}\qquad(1\le i\le d).
\]
Writing $\|z\|_{\wt}=\max_{1\le i\le d}|z_i|^{1/w_i}$ for the weighted quasi-norm, we have
\[
\mu(x)=\liminf_{q\to\infty}\min_{p\in\Z^d}q\|qx-p\|_{\wt}.
\]

\begin{theorem}\label{thm:hall}
Let $\wt$ be as above and let $\|\cdot\|$ be any norm on $\R^d$. There exists $t_0=t_0(\wt,\|\cdot\|)>0$ such that
\[
 [t_0,\infty)\subset\mathcal L.
\]
\end{theorem}

\begin{theorem}\label{thm:dimension}
Let $\wt$ be as above and let $\|\cdot\|$ be any norm on $\R^d$. There exist constants $c_0=c_0(\wt,\|\cdot\|)\in(0,1)$ and $C=C(\wt)>0$ such that for every $0<c<c_0$,
\begin{equation}\label{eq:main}
 \dimH\{x\in\R^d:\mu(x)=c\}\ge d-\frac{C}{\log(1/c)}.
\end{equation}
In particular,
\[
 \lim_{c\downarrow0}\dimH\{x\in\R^d:\mu(x)=c\}=d.
\]
\end{theorem}

\subsection{Related work}
In unweighted simultaneous approximation, refining earlier work with Moshchevitin~\cite{AkhunzhanovMoshchevitin}, Akhunzhanov~\cite[proof of Corollary~3]{Akhunzhanov} proved that for every norm on $\R^d$ there exists $\delta>0$ such that for all sufficiently small $\varepsilon>0$ the set
\[
 \bigl\{x\in\R^d:\varepsilon\le\mu(x)^{1/d}\le\varepsilon(1+\delta\varepsilon^{1+1/d})\bigr\}
\]
is uncountable. For the Euclidean norm, Ward~\cite[Theorem~1.1]{Ward} proved that for some $\delta>0$ and all sufficiently small $\varepsilon>0$,
\[
 \dimH\bigl\{x\in\R^d:\varepsilon\le\mu(x)^{1/d}\le\varepsilon(1+\delta\varepsilon^d)\bigr\}>0,
\]
and that this dimension tends to $d$ if $\delta=\delta(\varepsilon)\to\infty$ as $\varepsilon\downarrow0$. Kleinbock~\cite[Theorem~1.1]{Kleinbock} proved that for every norm on $\R^d$,
\[
 \overline{\{\mu(x):x\in\R^d\}}=\Bigl[0,\sup_{x\in\R^d}\mu(x)\Bigr].
\]

Recently, Cheung--Wang--Zhang~\cite[Theorem~1.2 and Proposition~6.1]{CWZ} proved that for every norm on $\R^2$, the unweighted Lagrange spectrum contains a Hall's ray. In our normalization, the level set $\{x\in\R^2:\mu(x)=c\}$ is uncountable for every sufficiently small $c>0$. They asked whether the unweighted spectrum contains a half-line in every dimension $d\ge2$ and whether $\dimH\{x\in\R^d:\mu(x)=c\}\to d$ as $c\downarrow0$~\cite[Section~1.3]{CWZ}. Theorems~\ref{thm:hall} and~\ref{thm:dimension} answer both questions for every norm and every choice of weights.

For $c>0$, set
\[
 \operatorname{Bad}(c)=\{x\in\R^d:\mu(x)\ge c\}.
\]
In the unweighted case, Simmons~\cite[Theorem~1.3]{Simmons} proved that for every norm on $\R^d$, as $c\downarrow0$,
\[
 \dimH\operatorname{Bad}(c)=d-\frac{d\,\vol_d(K)}{(d+1)\zeta(d+1)}c+o(c).
\]
The set $\operatorname{Bad}(\wt)=\bigcup_{c>0}\operatorname{Bad}(c)=\{x\in\R^d:\mu(x)>0\}$ of weighted badly approximable vectors has Lebesgue measure zero~\cite{Schmidt1960}, and Beresnevich--Nesharim--Yang~\cite{BNY} proved that it is hyperplane absolute winning.

For uniform approximation with respect to a norm $\|\cdot\|$ on $\R^d$ and $\varepsilon>0$, set
\[
 \operatorname{DI}(\varepsilon)=\biggl\{x\in\R^d:\min_{\substack{p\in\Z^d,\,q\in\N\\q<T}}\|D_{T/\varepsilon}(qx-p)\|<1\text{ for all sufficiently large }T\biggr\}.
\]
Kleinbock--Rao~\cite[Theorems~1.2 and~1.6(b)]{KR} proved that the set of weighted Dirichlet-improvable vectors contains $\operatorname{Bad}(\wt)$ for $\|\cdot\|_\infty$ and has full Hausdorff dimension for every norm on $\R^2$. In the unweighted case, the Dirichlet spectrum
\[
 \bigl\{\inf\{\varepsilon>0:x\in\operatorname{DI}(\varepsilon)\}:x\in\R^d\bigr\}
\]
was shown to be $[0,2/\sqrt3]$ for the Euclidean norm on $\R^2$ by Akhunzhanov--Shatskov~\cite{AS} and $[0,1]$ for the supremum norm in every dimension $d\ge2$ by Schleischitz~\cite{Schleischitz}; for every norm on $\R^d$, Agin--Weiss~\cite[Theorem~1]{AW} proved that it is a closed interval with dense uncountable level sets.
For the supremum norm, Yang--Zhu~\cite[Theorems~1.1 and~1.2]{YangZhu} proved that, as $\varepsilon\downarrow0$,
\[
 \dimH\operatorname{DI}(\varepsilon)-\left(d-\frac{1}{1+w_1}\right)\asymp_{\wt}
 \begin{cases}
  \sqrt{\varepsilon},& d=2,\\
  \varepsilon,& d\ge3,
 \end{cases}
\]
where $d-1/(1+w_1)$ is the Hausdorff dimension of the weighted singular set $\bigcap_{\varepsilon>0}\operatorname{DI}(\varepsilon)$.

For every norm and all sufficiently small $c>0$, the compact subset $F_c$ of $\{x\in\R^d:\mu(x)=c\}$ constructed in Section~\ref{sec:dimension} satisfies
\begin{equation}\label{eq:Fc-DI}
 F_c\cap\operatorname{DI}\bigl(b_1c^{1-1/(dw_1)}\bigr)=\varnothing
\end{equation}
for some $b_1=b_1(\wt,\|\cdot\|)>0$.

For nonincreasing approximation functions that decay faster than the Dirichlet rate, Bandi--de Saxc\'e~\cite{BandiSaxce} proved that the set of vectors with exact approximation order has the same Hausdorff dimension as the corresponding set of approximable vectors. Bandi--Fregoli~\cite[Theorem~2]{BandiFregoli} proved the weighted analogue for power laws.

Parkkonen--Paulin~\cite[Theorem~1.6]{PP} proved the existence of a Hall's ray in the asymptotic height spectrum of each end of a complete finite-volume manifold of dimension at least three with sectional curvature at most $-1$. Artigiani--Marchese--Ulcigrai~\cite{AMU} proved the analogous result for the Lagrange spectrum of a Veech surface.

\subsection{Proof outline}
Fix a sufficiently small $c>0$, and write $|v|=q$ and $\widehat v=p/q$ for $v=(p,q)\in\Z^d\times\N$. To obtain $\mu(x)\ge c$, we keep $D_{q/t}(qx-p)$ outside $K$ for all $0<t\le c$, all sufficiently large $q$ and all $p\in\Z^d$. For the reverse inequality we prescribe a sequence of best approximations.

Given an admissible rectangle $B(v)$ and $0<\varepsilon\le1/2$, Proposition~\ref{prop:prescription} gives $v_0=(p_0,q_0)$ and $v'$ such that
\[
 B(v')\subset B(v_0)\subset B(v),\qquad |v|<q_0<|v'|,
\]
with $B(v')$ admissible. Every $x\in B(v')$ has $v_0$ as a best approximation and satisfies
\begin{gather*}
 \|D_{q_0/t}(q_0x-p_0)\|<1\qquad\text{for all }t\ge(1+\varepsilon)c,\\
 \|D_{q/t}(qx-p)\|>1\qquad\text{for all }0<t\le c,\ p\in\Z^d\text{ and integers }\lambda_c|v|<q\le\lambda_c|v'|.
\end{gather*}
Here $\lambda_c\asymp c^{1/(dw_1)}$ is the same at every step (see~\eqref{eq:lambda-c}).

\begin{enumerate}[label=\textup{(\arabic*)},beginpenalty=10000]
\item \textbf{Admissible rectangles.}
As in Cheung~\cite{Cheung} and Cheung--Chevallier~\cite{CC}, to each primitive $v$ we attach a rectangle $B(v)$ centered at $\widehat v$ and a unimodular lattice $\Lambda(\widehat v,|v|)$ whose horizontal projection is the normalized Farey lattice at $\widehat v$. We call $B(v)$ admissible if the dual of this Farey lattice has no nonzero vector shorter than a fixed $\delta>0$ (see~\eqref{eq:admissible}).

We count primitive vectors of $\Lambda(\widehat v,|v|)$ and discard those for which the corresponding dual Farey lattice has a short nonzero vector, as in Liao--Shi--Solan--Tamam~\cite[Lemma~3.8]{LSST}. This gives $N_A$ pairwise disjoint admissible subrectangles $B(v_1)\subset B(v)$ with
\[
 N_A\asymp A^{d+1},\qquad A|v|\le |v_1|\le 2A|v|.
\]
We choose $A\asymp\lambda_c^{-1}$ so that the shortest-vector bound on $B(v)$ gives $\|D_{q/t}(qx-p)\|>1$ for all $0<t\le c$, $p\in\Z^d$ and integers $\lambda_c|v|<q\le\lambda_c|v_1|$ (Lemma~\ref{lem:free}).

\item \textbf{Boundary geometry and lattice selection.}
For a descendant $B(v_0)\subset B(v)$, let $x(z)\in B(v_0)$ be given by
\[
 D_{q_0/c}(q_0x(z)-p_0)=\Psi(z)=(z,f_\sigma(z)),\qquad z\in V,
\]
where $\sigma=1+\varepsilon/2$ and $\Psi$ parametrizes a piece of $\partial D_\sigma K$ over a small cube $V\subset\R^{d-1}$. We choose this patch near the $d$th coordinate axis so that its $b\varepsilon$-neighborhood is disjoint from $D_sK$ for $0<s\le1$ and lies in its interior for $s\ge1+\varepsilon$ (Lemma~\ref{lem:shell}). For the supremum norm,
\[
 f_\sigma(z)=\sigma^{w_d},\qquad q_0\|q_0x(z)-p_0\|_{\wt}=\sigma c.
\]

Put $r=c^{1/d}$ and $\rho=r^\theta$ with $0<\theta<w_d/(1+w_1)$ fixed. For $u=(p,q)\in\Z^d\times\N$ with $h=q/q_0\ge1$, set
\[
 \Delta(u)=\{x\in\R^d:\|rD_{q/c}(qx-p)\|_\infty<\rho\}.
\]
For small $c$ this rectangle contains all $x$ with $D_{q/t}(qx-p)\in K$ for some $0<t\le c$, since $K$ is bounded and $\rho/r\to\infty$ as $c\downarrow0$. Applying Minkowski's convex-body theorem to the dual Farey lattice at $\widehat u$ gives a primitive vector $(r^{-1}Z,k)\in\Lambda(\widehat v_0,q_0)^*$ with $|Z_i|\le rh^{w_i}$ such that
\[
 x(z)\in\Delta(u)\quad\Longrightarrow\quad |Z\cdot\Psi(z)-k|<d\rho/h
\]
(see~\eqref{eq:contact}). For the supremum norm, writing $Z=(Z',Z_d)$, we obtain the strip
\[
 |Z'\cdot z+\sigma^{w_d}Z_d-k|<d\rho/h.
\]
If $Z'$ is small and $\sigma^{w_d}Z_d$ is close to $k$, this strip may cover all of $V$.

For a large fixed $R$ we subdivide $V$ into nested families $\mathcal I_j$ of rectangles adapted to the scales $q_0R^j$. Given $H\ge2$, we choose $B(v_0)$ so that for $1\le h\le H$ the strip section~\eqref{eq:Eh} occupies less than an $R^{-1}$-fraction of $I\in\mathcal I_j$ whenever $F_h(Z,I)>\Theta$ (Proposition~\ref{prop:prep}). Here $\Theta$ is a fixed multiple of $\rho$ and $F_h$ measures the tangential components of $Z$ and the size of $Z_d$ at the scale of $I$ (see~\eqref{eq:F}).

When $K=[-1,1]^d$, all $Z$ for which this estimate fails lie in a single box for fixed $k$ and a dyadic interval of heights $h$. For general $K$ we use the volume bound in Appendix~\ref{app:dual}. We group the descendants by return height and apply Lemma~\ref{lem:affine} to count the exceptions. Averaging as in~\eqref{eq:failure-average} then gives a single $v_0$ for all $1\le h\le H$.

\item \textbf{Prescribing a best approximation.}
For $x$ near $x(V)$, the shortest-vector bound on the normalized Farey lattice at $\widehat v_0$ gives~\eqref{eq:below-window} for $(p,q)\notin\Z v_0$ with $1\le q<N_0$, where $N_0\asymp q_0/r$. This suffices to show that $v_0$ is a best approximation of $x$, since the comparison involves only $q\le q_0$. For $N\ge N_0$ we use the strip estimate up to height $N/q_0$ to find $x_*=x(z_*)$ such that
\[
 x_*\notin\Delta(u)\qquad\bigl(u=(p,q),\ p\in\Z^d,\ N_0\le q\le N\bigr).
\]
For each such $u$, we discard rectangles $I_j$ with $x(I_j)\cap\Delta(u)\ne\varnothing$ at the first level where $F_h(Z,I_j)\le\Theta$. Since $F_h(Z,V)>\Theta$ whenever $x(V)$ meets $\Delta(u)$, the strip estimate applies on the parent. For general $K$ we also discard rectangles on which the supporting slopes vary too much. By Appendix~\ref{app:oscillation}, their proportion decays geometrically in $j$.

Following an idea of An~\cite[Lemma~4.1]{An}, we divide the denominators at level $j$ into intervals. Within each interval we group the pairs $(u,I_j)$ by their common ancestor $I$ at level $j-g$. Put $P=q/(q_0R^j)$. For $P<r^{-4d}$ we take $g=1$. Let $a\cdot y=b$ be the hyperplane given by~\eqref{eq:minkowski-hyperplane} for a vector of least denominator in the group. For each $u=(p,q)$ in the group the integer $a\cdot p-bq$ is $o(1)$, so all $\widehat u$ lie on this hyperplane (Lemma~\ref{lem:immediate-loc}). The children discarded by this group therefore meet a single strip section in $I$, so their proportion is $O(R^{-1})$.

For $P\ge r^{-4d}$ we take $g\ge2$, increasing with $P$, and use dyadic intervals. The supporting normal vectors vary little on $I$, so the transformed dual vectors at this scale have pairwise exterior products of norm $o(r^{d-1})$. Since Minkowski's second theorem gives a lower bound $\gg r^{d-1}$ for independent vectors (see~\eqref{eq:wedge-lower}), the corresponding primitive integer vectors agree up to sign (Lemma~\ref{lem:delayed-loc}). All rectangles discarded by the group again meet a single strip section $E\subset I$. By the strip estimate in~\textup{(2)}, their parents cannot lie wholly in $E$ and hence meet $\partial E$. Thus the discarded fraction within $I$ decays geometrically in $g$ (Lemma~\ref{lem:rel-boundary}).

For large $R$, summing over $g$ shows that the proportion of surviving rectangles decreases by at most a factor of two at each level. We thus obtain $x_*$ by~\eqref{eq:extended} (Proposition~\ref{prop:buffer}). Taking $N/q_0\asymp_c\varepsilon^{-1/(1+w_d)}$, we apply Proposition~\ref{prop:return} to find an admissible rectangle $B(v')$ near $x_*$ on which $D_{q_0/c}(q_0x-p_0)$ stays within $b\varepsilon$ of $\Psi(z_*)$. Moreover,
\[
 \lambda_c|v'|\le N,\qquad |v'|\le C_c\varepsilon^{-\chi}|v|,
\]
where $\chi=\chi(\wt)>0$ and $C_c$ is independent of $v$ and $\varepsilon$.

\item \textbf{Sparse prescriptions and Hausdorff dimension.}
At each level $\ell\ge1$ we take all $N_A$ children from~\textup{(1)}. At levels $\ell=2^i$, $i\ge1$, we further apply Proposition~\ref{prop:prescription} with $\varepsilon=2^{-i}$ to each child. Since the successive intervals cover all sufficiently large denominators and $2^{-i}\to0$, every point of the resulting Cantor set satisfies $\mu(x)=c$ (Proposition~\ref{prop:cantor}).

By the bound on $|v'|$ in~\textup{(3)}, the extra steps add only $O_c((\log(\ell+2))^2)$ to the logarithm of the denominator up to level $\ell$. Giving each level-$\ell$ rectangle mass $N_A^{-\ell}$ yields Theorem~\ref{thm:dimension} and hence Theorem~\ref{thm:hall}.
\end{enumerate}

\subsection*{Notation}
For a lattice $L$ we write $L_\mathrm{prim}$ for its primitive vectors. For a subset $S$ of $L$, $S_\mathrm{prim}=S\cap L_\mathrm{prim}$. We write $x\cdot y$ for the standard Euclidean inner product, and $\|\cdot\|_2$ and $\|\cdot\|_\infty$ for the Euclidean and supremum norms. The norm $\|x\wedge y\|_2$ is the area of the parallelogram spanned by $x$ and $y$. Let $B_2(x,R)$ and $\overline B_2(x,R)$ be the open and closed Euclidean balls of radius $R$ centered at $x$. Unless otherwise indicated, implied constants depend only on $\wt$, $\|\cdot\|$, and fixed auxiliary exponents.

\section{Farey lattices and lattice estimates}\label{sec:farey-estimates}
\subsection{Farey lattices}\label{subsec:farey}
For a lattice $L$ of rank $k\ge1$ in a Euclidean space, its covolume $\covol L$ and dual lattice
\[
 L^*=\bigl\{y\in\operatorname{span}_{\R}L:y\cdot x\in\Z\text{ for all }x\in L\bigr\}
\]
are taken in $\operatorname{span}_{\R}L$. We write $\lambda_1(L)\le\cdots\le\lambda_k(L)$ for its successive minima with respect to $\|\cdot\|_2$. For $L\subset\R^n$, we also set
\[
 \lambda_1^\infty(L)=\min_{x\in L\setminus\{0\}}\|x\|_\infty.
\]

We identify $\R^{d+1}$ with $\R^d\times\R$ and denote the coordinate projection onto $\R^d$ by $\pi$. Let $\mathcal X_{d+1}=\SL_{d+1}(\R)/\SL_{d+1}(\Z)$ be the space of unimodular lattices in $\R^{d+1}$. For $g\in\mathrm{GL}_{d+1}(\R)$ and any full-rank lattice $\Lambda\subset\R^{d+1}$, we have $(g\Lambda)^*=g^{-\mathsf T}\Lambda^*$.

For $x\in\R^d$ and $t\in\R$, define
\[
 h_x=\begin{pmatrix}I_d&x\\0&1\end{pmatrix} \quad\text{and}\quad
 g_t=\operatorname{diag}(D_{e^t},e^{-t})\in\SL_{d+1}(\R).
\]
They satisfy the conjugation relation
\begin{equation}\label{eq:conjugation}
 g_t h_x g_t^{-1}=h_{e^t D_{e^t}x}.
\end{equation}
For $h>0$, $X\in\R^d$, and $(y,t)\in\R^d\times\R$, the induced dual transformation is
\begin{equation}\label{eq:dual-flow}
 (g_{\log h}h_X)^{-\mathsf T}(y,t)=\bigl(D_h^{-1}y, h(t-y\cdot X)\bigr).
\end{equation}

Suppose $\Lambda'\in\mathcal X_{d+1}$ contains $e_{d+1}=(0,1)$ as a primitive vector. Extending $e_{d+1}$ to a $\Z$-basis of $\Lambda'$ shows that $\pi(\Lambda')$ is unimodular. By the definition of the dual,
\begin{equation}\label{eq:horizontal-dual}
 (\Lambda')^*\cap(\R^d\times\{0\})=\pi(\Lambda')^*\times\{0\}.
\end{equation}
The identification $\eta\mapsto(\eta,0)$ preserves primitivity, since this intersection is a primitive sublattice of $(\Lambda')^*$. To obtain such a lattice from any $\Lambda\in\mathcal X_{d+1}$ and $v=(z,h)\in\Lambda_\mathrm{prim}$ with $h>0$, following~\cite[Sections~2 and~8.2]{SW} (see also~\cite[Section~4.3]{YangZhang}) we send $v$ to $e_{d+1}$ by setting
\begin{equation}\label{eq:Xv}
 X_v=-\frac{z}{h}\quad\text{and}\quad\Lambda_v=g_{\log h}h_{X_v}\Lambda.
\end{equation}
Since $g_{\log h}h_{X_v}v=e_{d+1}$, the vector $e_{d+1}$ is primitive in $\Lambda_v$, so the projected lattice
\begin{equation}\label{eq:Gamma-v}
 \Gamma_v=\pi(\Lambda_v)=\bigl\{D_h(z'+h'X_v):(z',h')\in\Lambda\bigr\}
\end{equation}
is unimodular. For $\varphi=(y,t)\in\Lambda^*$, formula~\eqref{eq:dual-flow} gives
\begin{equation}\label{eq:transport}
 (g_{\log h}h_{X_v})^{-\mathsf T}\varphi=(D_h^{-1}y,\varphi\cdot v)\in\Lambda_v^*.
\end{equation}
This map preserves primitivity.

Fix $0<c<1$ and set $r=c^{1/d}$. Following Dani~\cite[Section~2]{Dani}, for $x\in\R^d$ and $Q>0$ define
\begin{equation}\label{eq:scaled-lattice}
 \Lambda(x,Q)=\bigl\{(rD_{Q/c}(qx-p),q/Q):(p,q)\in\Z^{d+1}\bigr\}.
\end{equation}
Since $\det(rD_{Q/c})=Q$, this lattice is unimodular, and $g_t\Lambda(x,Q)=\Lambda(x,e^tQ)$. Its dual is
\begin{equation}\label{eq:scaled-dual}
 \Lambda(x,Q)^*=\bigl\{(r^{-1}D_{c/Q}a,Q(b-a\cdot x)):(a,b)\in\Z^{d+1}\bigr\}.
\end{equation}
For $X\in\R^d$ and $x'=x+(rQ)^{-1}D_{c/Q}X$, we have $\Lambda(x',Q)=h_X\Lambda(x,Q)$.

For $v=(p,q)\in\Z^d\times\N$, write $|v|=q$ and $\widehat v=p/q$. For $x\in\R^d$ and $Q>0$, set
\begin{equation}\label{eq:rectangles}
 U=[-1/2,1/2]^d,\qquad B(x,Q)=x+(rQ)^{-1}D_{c/Q}U,\quad\text{and}\quad B(v)=B(\widehat v,q).
\end{equation}
The closed rectangle $B(x,Q)$ has volume $Q^{-(d+1)}$. We suppress the dependence of $\Lambda(x,Q)$ and $B(x,Q)$ on $c$.

When $v=(p,q)\in(\Z^d\times\N)_\mathrm{prim}$, the vector $e_{d+1}$ is primitive in $\Lambda(\widehat v,q)$, so the normalized Farey lattice
\begin{equation}\label{eq:normalized-farey}
 \pi(\Lambda(\widehat v,q))=rD_{q/c}(\Z^d+\Z\widehat v)
\end{equation}
is unimodular (see~\cite[Section~4]{CC} and, for $d=2$, \cite[Section~5.2]{LSST}). By~\eqref{eq:horizontal-dual} and~\eqref{eq:scaled-dual}, its dual is
\begin{equation}\label{eq:farey-dual}
 \pi(\Lambda(\widehat v,q))^*=\bigl\{r^{-1}D_{c/q}a:a\in\Z^d,\ a\cdot\widehat v\in\Z\bigr\}.
\end{equation}
More generally, for any $v=(p,q)\in\Z^d\times\N$, write $v=nv'$ with $n\in\N$ and $v'=(p',q')\in(\Z^d\times\N)_{\mathrm{prim}}$. Since $\pi(\Lambda(\widehat v',q'))^*$ is unimodular and $[-1,1]^d$ has volume $2^d$, Minkowski's convex-body theorem~\cite[Chapter~III, Theorem~II]{Cassels} and~\eqref{eq:farey-dual} yield a nonzero $a\in\Z^d$ with $a\cdot\widehat v'\in\Z$ and $\|r^{-1}D_{c/q'}a\|_\infty\le1$. Dividing $(a,a\cdot\widehat v')$ by its greatest common divisor and using $\widehat v=\widehat v'$ and $q'\le q$, we obtain $(a_v,b_v)\in(\Z^{d+1})_{\mathrm{prim}}$ satisfying
\begin{equation}\label{eq:minkowski-hyperplane}
 a_v\cdot p=b_vq\qquad\text{and}\qquad \|r^{-1}D_{c/q}a_v\|_\infty\le1.
\end{equation}

\subsection{Lattice estimates}\label{subsec:lattice-estimates}
We recall some standard facts from the geometry of numbers (see Cassels~\cite{Cassels}). Let $L$ be a lattice of rank $k\ge1$. By Minkowski's second theorem and the transference inequalities~\cite[Chapter~VIII, Theorems~V and~VI]{Cassels},
\[
 \prod_{i=1}^k\lambda_i(L)\asymp_k\covol L
 \qquad\text{and}\qquad
 1\le\lambda_1(L)\lambda_k(L^*)\ll_k1.
\]
By~\cite[Chapter~V, Lemma~8]{Cassels}, we may choose a half-open fundamental parallelepiped $P_L$ of $L$ containing $0$ with $\diam P_L\ll_k\lambda_k(L)$. Thus, if $\lambda_1(L)\ge\tau>0$, we have
\begin{equation}\label{eq:domain}
 \diam P_L\ll_k\lambda_k(L)\ll_k\tau^{1-k}\covol L
 \qquad\text{and}\qquad
 \diam P_{L^*}\ll_k\tau^{-1}.
\end{equation}
In particular, if $L$ is unimodular, then $\lambda_1(L^*)\ge1/\lambda_k(L)\gg_k\tau^{k-1}$.

Let $W$ be a primitive sublattice of $L^*$ of rank $j$ with $1\le j<k$. Extending a $\Z$-basis of $W$ to a $\Z$-basis of $L^*$ and taking the dual basis shows that $L\cap W^\perp$ has rank $k-j$. Moreover, by Martinet~\cite[Corollary~1.3.5]{Martinet},
\begin{equation}\label{eq:orthcovol}
 \covol(L\cap W^\perp)=\covol(L)\covol(W).
\end{equation}

\begin{lemma}\label{lem:primitive-uniform}
Let $\Omega\subset\R^{d+1}$ be a fixed compact convex polytope, and set $n=d+1$. For every unimodular lattice $\Lambda\subset\R^{d+1}$ with $\lambda_1(\Lambda)\ge\tau$, where $0<\tau\le1$, and every $A\ge1$,
\[
 \#(\Lambda_\mathrm{prim}\cap A\Omega)
 =\frac{\vol_n\Omega}{\zeta(n)}A^n+O_{d,\Omega}(\tau^{-d}A^{n-1}).
\]
\end{lemma}
\begin{proof}
Choose $R\ge1$ with $\Omega\subset\overline B_2(0,R)$ and put $\lambda=\lambda_n(\Lambda)$. By~\eqref{eq:domain}, $\lambda\ll_n\tau^{1-n}$. We first show that for every $s>0$,
\[
 N(s)\coloneqq\#\bigl((\Lambda\setminus\{0\})\cap s\Omega\bigr)
 =s^n\vol_n\Omega+O_{n,\Omega}\bigl((s/\tau)^{n-1}\bigr).
\]
If $Rs<\lambda$, the points counted by $N(s)$ span a subspace of dimension at most $n-1$. If $Rs<\tau$, then $N(s)=0$. Otherwise, packing disjoint balls of radius $\tau/2$ about these points in the subspace gives
\[
 N(s)\ll_{n,\Omega}(s/\tau)^{n-1}.
\]
The main term satisfies the same bound since $s^n\le\lambda s^{n-1}$.

If $Rs\ge\lambda$, the union of the translates $v+P_\Lambda$ for $v\in\Lambda\cap s\Omega$ differs from $s\Omega$ only within distance $O_n(\lambda)$ of $\partial(s\Omega)$. Since $\partial(s\Omega)$ lies in a union of $O_\Omega(1)$ hyperplanes and $\lambda\le Rs$, this neighborhood has volume $O_{n,\Omega}(\lambda s^{n-1})$. Each translate has volume one, so
\[
 \bigl|N(s)-s^n\vol_n\Omega\bigr|
 \ll_{n,\Omega}1+\lambda s^{n-1}\ll_{n,\Omega}(s/\tau)^{n-1},
\]
where the term $1$ accounts for the possible removal of the origin.

By M\"obius inversion, with $\mu_\mathrm{M}$ denoting the M\"obius function,
\begin{align*}
 \#(\Lambda_\mathrm{prim}\cap A\Omega)
 &=\sum_{k\ge1}\mu_\mathrm{M}(k)N(A/k)\\
 &=\frac{\vol_n\Omega}{\zeta(n)}A^n+O_{n,\Omega}\bigl((A/\tau)^{n-1}\bigr),
\end{align*}
since $\sum_{k\ge1}k^{1-n}<\infty$ for $n=d+1\ge3$.
\end{proof}

By~\eqref{eq:horizontal-dual} and~\eqref{eq:transport}, the primitive vectors of $\Gamma_v^*$ correspond to the primitive vectors $\varphi\in\Lambda^*$ with $\varphi\cdot v=0$. In Section~\ref{subsec:single-range} we shall also need to count pairs $(v,\varphi)$ with $\varphi\cdot v=k\ne0$.

\begin{samepage}
\begin{lemma}\label{lem:affine}
Let $\Lambda\in\mathcal X_{d+1}$ with $\lambda_1(\Lambda)\ge\tau$, where $0<\tau\le1$. Fix $C\ge1$, $0<R_h\le R_z$, and an interval $J$ of length at most $R_h$. Let $\mathcal Y\subset\Lambda^*_{\mathrm{prim}}$ be a set of vectors $\varphi=(y,t)$ satisfying
\[
 |t|\le C\|y\|_2,\qquad \|\varphi\|_2\le C R_h\tau^{d-1}.
\]
Put $E=\pi(\mathcal Y)+[-D_0,D_0]^d$, where $D_0=C_d/\tau$ and $C_d$ is a sufficiently large constant depending only on $d$. Then for every $k\in\Z$,
\begin{equation}\label{eq:pair-count}
 \sum_{\varphi\in\mathcal Y}
 \#\bigl\{v=(z,h)\in\Lambda:\varphi\cdot v=k,\ \|z\|_\infty\le R_z,\ h\in J\bigr\}
 \ll_{d,C} R_z^{d-1}R_h\,\vol_d(E).
\end{equation}
\end{lemma}
\end{samepage}
\begin{proof}
Fix $\varphi=(y,t)\in\mathcal Y$ and let $S_\varphi$ be the set of $v$ counted in~\eqref{eq:pair-count} for this $\varphi$. By~\eqref{eq:orthcovol} with $W=\Z\varphi$, the lattice $L=\Lambda\cap\ker\varphi$ has rank $d$ and covolume $\|\varphi\|_2$. Since $\lambda_1(L)\ge\tau$, \eqref{eq:domain} gives
\[
 \diam P_L\ll_d\tau^{1-d}\|\varphi\|_2\ll_{d,C}R_h.
\]
The vectors in $S_\varphi$ lie in a single coset of $L$, so the translates $v+P_L$ for $v\in S_\varphi$ are pairwise disjoint in the hyperplane $y\cdot z+th=k$. Choose $i$ with $|y_i|=\|y\|_\infty$. Since $|t|\le C\|y\|_2$, we have $|y_i|\asymp_{d,C}\|\varphi\|_2$. On this hyperplane the projection omitting $z_i$ is one-to-one with Jacobian $|y_i|/\|\varphi\|_2$. Each projected translate therefore has volume $|y_i|$. Since $R_h\le R_z$, their union lies in a box with $d-1$ sides of length $O_{d,C}(R_z)$ and one of length $O_{d,C}(R_h)$. Hence
\[
 \#S_\varphi\ll_{d,C}\frac{R_z^{d-1}R_h}{|y_i|}
 \ll_{d,C}\frac{R_z^{d-1}R_h}{\|\varphi\|_2}.
\]

To sum this bound over $\mathcal Y$, we use positive integer multiples of $\varphi$. By~\eqref{eq:domain}, we may choose $C_d$ so that $P=P_{\Lambda^*}$ has diameter at most $D_0/2$. For each $\varphi\in\mathcal Y$ put
\[
 m_\varphi=\left\lceil\frac{D_0}{2\|\varphi\|_2}\right\rceil
 \qquad\text{and}\qquad
 U_\varphi=\bigcup_{m=1}^{m_\varphi}(m\varphi+P).
\]
By primitivity, the vectors $m\varphi$ are distinct as $m$ and $\varphi$ vary. Thus the sets $U_\varphi$ are pairwise disjoint and $\vol_{d+1}(U_\varphi)=m_\varphi\asymp 1+D_0/\|\varphi\|_2$.

Since $(m_\varphi-1)\|\varphi\|_2<D_0/2$, every $(\tilde y,\tilde t)\in U_\varphi$ lies within distance $D_0$ of $\varphi$. It follows that
\[
 \int_{U_\varphi}\frac{d\tilde t\,d\tilde y}{D_0+\|\tilde y\|_2}
 \gg\frac{m_\varphi}{D_0+\|\varphi\|_2}
 \asymp\frac{1}{\|\varphi\|_2}.
\]
Moreover, $\tilde y\in E$ and $|\tilde t|\le |t|+D_0\le(C+1)(D_0+\|\tilde y\|_2)$. Summing over $\varphi$ and integrating first in $\tilde t$ gives
\[
 \sum_{\varphi\in\mathcal Y}\frac1{\|\varphi\|_2}
 \ll\int_E\int_{|\tilde t|\le(C+1)(D_0+\|\tilde y\|_2)}
 \frac{d\tilde t\,d\tilde y}{D_0+\|\tilde y\|_2}
 =2(C+1)\vol_d(E).\qedhere
\]
\end{proof}

Liao--Shi--Solan--Tamam~\cite[Lemma~3.8]{LSST} bounded the number of primitive vectors $v$ with short nonzero vectors in $\Gamma_v^*$ when $d=2$. We next prove the corresponding estimate in general dimension.
\begin{lemma}\label{lem:dual-sieve}
Fix $0<\delta<1$. For every unimodular lattice $\Lambda\subset\R^{d+1}$ with $\lambda_1(\Lambda)\ge\tau$, where $0<\tau\le1$, and every $H\ge(\delta\tau)^{-1/w_d}$,
\[
 \#\bigl\{v=(z,h)\in\Lambda_\mathrm{prim}:H\le h\le2H,\ X_v\in U,\ \lambda_1(\Gamma_v^*)<\delta\bigr\}
 \ll_d\delta^d H^{d+1}.
\]
\end{lemma}
\begin{proof}
For each such $v=(z,h)$, choose $\eta\in(\Gamma_v^*)_\mathrm{prim}$ with $\|\eta\|_2<\delta$. By~\eqref{eq:horizontal-dual} and~\eqref{eq:transport}, the corresponding $\varphi=(y,t)\in\Lambda^*_\mathrm{prim}$ satisfies
\[
 \varphi\cdot v=0,\qquad y=D_h\eta,\qquad t=y\cdot X_v.
\]
Let $\mathcal Y$ be the set of all $\varphi$ so obtained. Since $h\le2H$ and $X_v\in U$, we have
\[
 |y_i|\le2\delta H^{w_i}\quad(1\le i\le d)
 \qquad\text{and}\qquad |t|\le\tfrac{\sqrt d}{2}\|y\|_2.
\]
Now $\delta H^{w_i}\ge\delta H^{w_d}\ge\tau^{-1}$ for every $i$. Thus, with $E$ and $D_0$ as in Lemma~\ref{lem:affine},
\begin{align*}
 \|\varphi\|_2&\ll_d\delta H^{w_1}
 \le H^{1-(d-1)w_d}\le H\tau^{d-1},\\
 \vol_d(E)&\le\prod_{i=1}^d(4\delta H^{w_i}+2D_0)\ll_d\delta^d H.
\end{align*}
Since $\|z\|_\infty=h\|X_v\|_\infty\le H$, each such $v$ occurs in at least one pair in~\eqref{eq:pair-count} with $R_z=R_h=H$, $J=[H,2H]$, and $k=0$. Thus Lemma~\ref{lem:affine} bounds the number of these vectors by
\[
 O_d\bigl(H^d\vol_d(E)\bigr)=O_d(\delta^d H^{d+1}).\qedhere
\]
\end{proof}

\subsection{Primitive vectors}\label{subsec:primitive}
Let $\Lambda\in\mathcal X_{d+1}$ and $v=(z,h)\in\Lambda_\mathrm{prim}$ with $h>0$. With $X_v$ as in~\eqref{eq:Xv}, define
\begin{equation}\label{eq:phi-v}
 \phi_v(X)=X_v+h^{-1}D_h^{-1}X.
\end{equation}
By~\eqref{eq:conjugation}, for every $X\in\R^d$,
\[
 g_{\log h}h_{\phi_v(X)}=h_X g_{\log h}h_{X_v}.
\]
For $\Lambda=\Lambda(x,Q)$, write $v'=(p',q')$ for the primitive integer vector corresponding to $v$, so that $v=(rD_{Q/c}(q'x-p'),q'/Q)$. Then
\begin{equation}\label{eq:primitive-coords}
 q'=hQ\quad\text{and}\quad \widehat v'=x+(rQ)^{-1}D_{c/Q}X_v.
\end{equation}
Combining this with~\eqref{eq:Xv}, \eqref{eq:rectangles}, and~\eqref{eq:phi-v} gives
\begin{equation}\label{eq:rectangle-transfer}
 B(v')=x+(rQ)^{-1}D_{c/Q}\phi_v(U)\quad\text{and}\quad \Lambda(\widehat v',q')=\Lambda_v.
\end{equation}
By~\eqref{eq:normalized-farey}, $\Gamma_v=\pi(\Lambda_v)$ is the normalized Farey lattice associated with $v'$.

\begin{proposition}\label{prop:return}
There exist constants $b_0\in(0,1]$, $\gamma_0\in(0,1/2]$, and a set $\K\subset\mathcal X_{d+1}$, all depending only on $d$, such that every $\Lambda'\in\K$ contains $e_{d+1}$ as a primitive vector and, with $\Gamma=\pi(\Lambda')$,
\[
 \min\Bigl\{\lambda_1^\infty(\Gamma),\ \inf_{X\in U}\lambda_1^\infty(h_X\Lambda')\Bigr\}\ge\gamma_0.
\]
In particular, $\lambda_1(\Lambda')\ge\gamma_0$. There exists $C_0=C_0(d,\wt)\ge2$ such that whenever $\Lambda\in\mathcal X_{d+1}$, $0<\tau\le1$, $\lambda_1(\Lambda)\ge\tau$, and $A\ge C_0\tau^{-1/w_d}$, there are at least $b_0A^{d+1}$ primitive vectors $v=(z,h)\in\Lambda$ satisfying
\[
 A\le h\le2A\quad\text{and}\quad\Lambda_v\in\K,
\]
for which the rectangles $\phi_v(U)$ are pairwise disjoint subsets of $U$.
\end{proposition}
\begin{proof}
Consider the compact convex polytope
\[
 \Omega=\bigl\{(z,h)\in\R^d\times\R:1\le h\le2,\ -z/h\in\tfrac12 U\bigr\},
\]
and set $c_\Omega=\vol_{d+1}(\Omega)/\zeta(d+1)$. For $0<\delta\le1/2$, define
\begin{equation}\label{eq:lattice-family}
 \K=\bigl\{\Lambda'\in\mathcal X_{d+1}:e_{d+1}\in(\Lambda')_{\mathrm{prim}}\text{ and }\lambda_1(\pi(\Lambda')^*)\ge\delta\bigr\}.
\end{equation}
For $v\in\Lambda_\mathrm{prim}\cap A\Omega$, we have $X_v\in\tfrac12 U$. By~\eqref{eq:Xv} and~\eqref{eq:Gamma-v}, $\Lambda_v\in\K$ if and only if $\lambda_1(\Gamma_v^*)\ge\delta$. Thus, for $A\ge(\delta\tau)^{-1/w_d}$, Lemmas~\ref{lem:primitive-uniform} and~\ref{lem:dual-sieve} with $H=A$ give
\begin{align*}
 \#\bigl\{v\in\Lambda_\mathrm{prim}\cap A\Omega:\Lambda_v\in\K\bigr\}
 &=c_\Omega A^{d+1}+O_d\bigl(\tau^{-d}A^d+\delta^d A^{d+1}\bigr)\\
 &=\bigl(c_\Omega+O_d(\delta^d)\bigr)A^{d+1},
\end{align*}
since $w_d\le1/d$ implies $A\ge(\delta\tau)^{-d}$. Fix $\delta=\delta(d)$ small enough that this number is at least $\tfrac12c_\Omega A^{d+1}$, and set $C_0=\delta^{-1/w_d}$.

For $\Lambda'\in\K$, put $\Gamma=\pi(\Lambda')$. Since $\Gamma^*$ is unimodular and $\lambda_1(\Gamma^*)\ge\delta$, Section~\ref{subsec:lattice-estimates} gives
\[
 \lambda_1^\infty(\Gamma)\ge d^{-1/2}\lambda_1(\Gamma)\gg_d\delta^{d-1}.
\]
Thus we may choose $\gamma_0\in(0,1/2]$ depending only on $d$ such that $\lambda_1^\infty(\Gamma)\ge2\gamma_0$ for every $\Lambda'\in\K$. For $X\in U$ and $(z,u)\in\Lambda'\setminus\{0\}$ with $z\ne0$, we have
\[
 2\gamma_0\le\|z\|_\infty
 \le\|z+uX\|_\infty+\frac12|u|
 \le\frac32\|h_X(z,u)\|_\infty.
\]
If $z=0$, then $|u|\ge1$ and $h_X(z,u)=(uX,u)$. Thus $\lambda_1^\infty(h_X\Lambda')\ge\gamma_0$ for every $X\in U$.

It remains to select pairwise disjoint rectangles. Let $v=(z,h)$ and $v'=(z',h')$ be distinct vectors in $\Lambda_\mathrm{prim}\cap A\Omega$ with $\Lambda_v,\Lambda_{v'}\in\K$. Since $h,h'>0$, the vectors are not collinear. By~\eqref{eq:Gamma-v},
\[
 D_h(z'+h'X_v)=h'D_h(X_v-X_{v'})\in\Gamma_v\setminus\{0\}.
\]
As $A\le h,h'\le2A$ and $\lambda_1^\infty(\Gamma_v)\ge\gamma_0$, this yields
\[
 \|AD_A(X_v-X_{v'})\|_\infty\ge2^{-1-w_1}\gamma_0\ge\gamma_0/4.
\]
Since $AD_A\phi_v(U)\subset AD_A X_v+U$, the separation estimate implies that each rectangle intersects at most $O_d(1)$ others. A maximal pairwise disjoint subfamily therefore contains at least $b_0 A^{d+1}$ rectangles, for some $b_0\in(0,1]$ depending only on $d$. Since $X_v\in\tfrac12 U$ and $h\ge A\ge2$, for every $X\in U$ we have
\[
 \|\phi_v(X)\|_\infty\le\frac14+\frac{1}{2h^{1+w_d}}\le\frac12,
\]
so $\phi_v(U)\subset U$.
\end{proof}

\section{Construction of nested rectangles}\label{sec:nested-rectangles}
\subsection{Admissible rectangles}\label{subsec:free-returns}
Write $\Q=(\Z^d\times\N)_\mathrm{prim}$. Fix constants $k_-,k_+$ with $0<k_-\le1\le k_+$ such that $[-k_-,k_-]^d\subset K\subset[-k_+,k_+]^d$. Thus, for all $z\in\R^d$,
\[
 k_+^{-1}\|z\|_\infty\le\|z\|\le k_-^{-1}\|z\|_\infty.
\]

Fix $b_0$, $\gamma_0$, and $C_0$ as in Proposition~\ref{prop:return}, with $\K$ as in~\eqref{eq:lattice-family}. Recall that $r=c^{1/d}$. Set
\begin{equation}\label{eq:lambda-c}
 \lambda_c=\left(\frac{2k_+r}{\gamma_0}\right)^{1/w_1}.
\end{equation}
We take $c$ sufficiently small that $\lambda_c<1$.

Define
\begin{equation}\label{eq:admissible}
 \Q_c=\bigl\{v\in\Q:\Lambda(\widehat v,|v|)\in\K\bigr\}.
\end{equation}
We call $B(v)$ admissible if $v\in\Q_c$. To see that $\Q_c$ is nonempty, note from~\eqref{eq:scaled-lattice} that $\Lambda(0,1)=\{(rD_{1/c}p,q):(p,q)\in\Z^{d+1}\}$. Every vector with $q\ne0$ has Euclidean length at least $1$, while for $q=0$ the minimum length over $p\in\Z^d\setminus\{0\}$ is attained at $p=\pm e_d$, giving
\[
 \lambda_1(\Lambda(0,1))=rc^{-w_d}=c^{1/d-w_d}\in(0,1].
\] Applying Proposition~\ref{prop:return} to $\Lambda(0,1)$ at scale $A_0=C_0c^{1-1/(dw_d)}$ and using~\eqref{eq:primitive-coords} and~\eqref{eq:rectangle-transfer} with $x=0$ and $Q=1$ yields $v'\in\Q$ with $A_0\le|v'|\le2A_0$ and $\Lambda(\widehat v',|v'|)\in\K$, so $\Q_c\ne\varnothing$.

Let $v_0=(p_0,q_0)\in\Q_c$ and put $\Lambda=\Lambda(\widehat v_0,q_0)\in\K$. For $x\in B(v_0)$, we have $\Lambda(x,q_0)=h_X\Lambda$ with $X=rq_0D_{q_0/c}(x-\widehat v_0)\in U$. By Proposition~\ref{prop:return}, $\lambda_1^\infty(\Lambda(x,q_0))\ge\gamma_0$. Thus, for every $p\in\Z^d$ and every integer $1\le q<\gamma_0q_0$, the vector $(rD_{q_0/c}(qx-p),q/q_0)\in\Lambda(x,q_0)$ has last coordinate less than $\gamma_0$, and hence
\begin{equation}\label{eq:rect-short-height}
 \|rD_{q_0/c}(qx-p)\|_\infty\ge\gamma_0.
\end{equation}
In particular, since $q/q_0<\gamma_0<1$ and~\eqref{eq:lambda-c} gives $\gamma_0\lambda_c^{w_1}=2k_+r$, for $\lambda_c q_0<q<\gamma_0 q_0$ we have
\[
 \|rD_{q/c}(qx-p)\|_\infty\ge(q/q_0)^{w_1}\|rD_{q_0/c}(qx-p)\|_\infty>\gamma_0\lambda_c^{w_1}=2k_+r,
\]
and therefore
\begin{equation}\label{eq:parent-gap}
 \|D_{q/c}(qx-p)\|_\infty>k_+\qquad\text{for all }x\in B(v_0),\ p\in\Z^d,\text{ and integers }\lambda_c q_0<q<\gamma_0 q_0.
\end{equation}

Set
\begin{equation}\label{eq:A-NA}
 A=\frac{\gamma_0}{4\lambda_c}\qquad\text{and}\qquad N_A=\lfloor b_0 A^{d+1}\rfloor.
\end{equation}
For sufficiently small $c$, we have $A\ge C_0\gamma_0^{-1/w_d}$ and $N_A\ge2$. Since $\lambda_1(\Lambda)\ge\gamma_0$ on $\K$, Proposition~\ref{prop:return} allows us to fix, for each $\Lambda\in\K$, a subset
\[
 \mathcal F_1(\Lambda)\subset\bigl\{v=(z,h)\in\Lambda_{\mathrm{prim}}:A\le h\le2A,\ \Lambda_v\in\K\bigr\}
\]
with $\#\mathcal F_1(\Lambda)=N_A$ such that the rectangles $\phi_v(U)$ ($v\in\mathcal F_1(\Lambda)$) are pairwise disjoint subsets of $U$.

\begin{lemma}\label{lem:free}
Let $v_0=(p_0,q_0)\in\Q_c$ and $\Lambda=\Lambda(\widehat v_0,q_0)$. For every $v=(z,h)\in\mathcal F_1(\Lambda)$, the corresponding primitive integer vector $v'=(p',q')$ satisfies
\[
 v'\in\Q_c\qquad\text{and}\qquad Aq_0\le q'=hq_0\le2Aq_0.
\]
The $N_A$ rectangles $B(v')$ are pairwise disjoint subsets of $B(v_0)$, and every $x\in B(v')$ satisfies $\|D_{q/c}(qx-p)\|_\infty>k_+$ for all $p\in\Z^d$ and integers $\lambda_c q_0<q\le\lambda_c q'$.
\end{lemma}
\begin{proof}
By~\eqref{eq:primitive-coords} and~\eqref{eq:rectangle-transfer}, $q'=hq_0$ and $\Lambda(\widehat v',q')=\Lambda_v\in\K$, so $v'\in\Q_c$. Moreover, \eqref{eq:rectangle-transfer} shows that the affine map $X\mapsto\widehat v_0+(rq_0)^{-1}D_{c/q_0}X$ sends $U$ onto $B(v_0)$ and each $\phi_v(U)$ onto $B(v')$, so the rectangles $B(v')$ are pairwise disjoint subsets of $B(v_0)$. Since $B(v')\subset B(v_0)$ and $\lambda_c q'\le2A\lambda_c q_0=\gamma_0 q_0/2$ by~\eqref{eq:A-NA}, the inequality $\|D_{q/c}(qx-p)\|_\infty>k_+$ for $\lambda_c q_0<q\le\lambda_c q'$ follows from~\eqref{eq:parent-gap}.
\end{proof}

\subsection{Iteration}\label{subsec:iteration}
For later use, set
\[
 \varepsilon_A=d+1-\frac{\log N_A}{\log(2A)}.
\]
Since $\frac12 b_0 A^{d+1}\le N_A\le b_0 A^{d+1}$ for sufficiently large $A$, we have
\begin{equation}\label{eq:branch-exponent}
 N_A=(2A)^{d+1-\varepsilon_A}\qquad\text{and}\qquad
 0<\varepsilon_A\le\frac{(d+1)\log2+\log(2/b_0)}{\log(2A)}\ll_d\frac{1}{\log A}.
\end{equation}

For each $\Lambda\in\K$, set $\mathcal F_0(\Lambda)=\{e_{d+1}\}$ and, for every integer $\ell\ge1$, define
\[
 \mathcal F_{\ell+1}(\Lambda)=\bigcup_{v=(z,h)\in\mathcal F_\ell(\Lambda)}(g_{\log h}h_{X_v})^{-1}\mathcal F_1(\Lambda_v).
\]

\begin{lemma}\label{lem:iteration}
Let $\Lambda\in\K$ and let $\ell\ge0$ be an integer.
\begin{enumerate}[label=\textup{(\arabic*)},beginpenalty=10000]
\item The set $\mathcal F_\ell(\Lambda)$ consists of $N_A^\ell$ primitive vectors $v=(z,h)\in\Lambda$ with
\[
 A^\ell\le h\le(2A)^\ell,\qquad X_v\in U,\qquad \Lambda_v\in\K.
\]
The rectangles $\phi_v(U)$ are pairwise disjoint subsets of $U$.
\item For every integer $n\ge\ell$,
\[
 \mathcal F_n(\Lambda)=\bigsqcup_{v=(z,h)\in\mathcal F_{n-\ell}(\Lambda)}(g_{\log h}h_{X_v})^{-1}\mathcal F_\ell(\Lambda_v).
\]
For $v=(z,h)\in\mathcal F_{n-\ell}(\Lambda)$ and $w=(z',h')\in\mathcal F_\ell(\Lambda_v)$, the vector $u=(g_{\log h}h_{X_v})^{-1}w$ satisfies
\[
 \Lambda_u=g_{\log h'}h_{X_w}\Lambda_v.
\]
\item If $\Lambda=\Lambda(\widehat v_0,q_0)$ for $v_0=(p_0,q_0)\in\Q_c$, then for every $v=(z,h)\in\mathcal F_\ell(\Lambda)$ the corresponding primitive integer vector $v'=(p',q')$ satisfies
\[
 v'\in\Q_c,\qquad q'=hq_0,\qquad B(v')\subset B(v_0),\qquad \Lambda(\widehat v',q')=\Lambda_v,
\]
and $\|D_{q/c}(qx-p)\|_\infty>k_+$ for all $x\in B(v')$, $p\in\Z^d$, and integers $\lambda_c q_0<q\le\lambda_c q'$.
\end{enumerate}
\end{lemma}
\begin{proof}
We first prove~\textup{(1)} by induction on $\ell\ge0$. For $\ell=0$, we have $\mathcal F_0(\Lambda)=\{e_{d+1}\}$, where $e_{d+1}\in\Lambda_{\mathrm{prim}}$ has height $1$, $X_{e_{d+1}}=0\in U$, $\Lambda_{e_{d+1}}=\Lambda\in\K$, and $\phi_{e_{d+1}}(U)=U$. For the general composition step, let $v=(z,h)\in\Lambda_\mathrm{prim}$ and $w=(z',h')\in(\Lambda_v)_\mathrm{prim}$ with $h,h'>0$, and set $u=(g_{\log h}h_{X_v})^{-1}w$. Then $u\in\Lambda_{\mathrm{prim}}$, its last coordinate is $hh'$, and $X_u=X_v+h^{-1}D_h^{-1}X_w=\phi_v(X_w)$. From~\eqref{eq:phi-v} and~\eqref{eq:conjugation}, we obtain
\[
 \phi_u=\phi_v\circ\phi_w,\qquad
 g_{\log(hh')}h_{X_u}=g_{\log h'}h_{X_w}g_{\log h}h_{X_v},\qquad
 \Lambda_u=g_{\log h'}h_{X_w}\Lambda_v.
\]
Now assume~\textup{(1)} holds at level $\ell$. For each $v=(z,h)\in\mathcal F_\ell(\Lambda)$, since $\Lambda_v\in\K$, the $N_A$ vectors $w=(z',h')\in\mathcal F_1(\Lambda_v)$ have heights $h'\in[A,2A]$, satisfy $\Lambda_w\in\K$, and give pairwise disjoint rectangles $\phi_w(U)\subset U$. Since $\phi_v$ is an invertible affine map, the corresponding vectors $u=(g_{\log h}h_{X_v})^{-1}w$ have heights $hh'\in[A^{\ell+1},(2A)^{\ell+1}]$, satisfy $\Lambda_u=\Lambda_w\in\K$, and yield $N_A$ pairwise disjoint rectangles $\phi_u(U)=\phi_v(\phi_w(U))\subset\phi_v(U)$, with $X_u=\phi_u(0)\in U$. Since the rectangles $\phi_v(U)$ ($v\in\mathcal F_\ell(\Lambda)$) are pairwise disjoint subsets of $U$, all $N_A^{\ell+1}$ rectangles $\phi_u(U)$ are pairwise disjoint subsets of $U$, completing the induction for~\textup{(1)}.

For~\textup{(2)}, the cases $\ell=0$ and $n=\ell$ follow from $\mathcal F_0(\Lambda')=\{e_{d+1}\}$, $X_{e_{d+1}}=0$, and $\Lambda_{e_{d+1}}=\Lambda'$. For $n>\ell\ge1$, iterating the recursive definition from level $n-\ell$ and applying the composition identities above gives the decomposition, which is disjoint by~\textup{(1)} and the nesting of the rectangles, together with $\Lambda_u=g_{\log h'}h_{X_w}\Lambda_v$.

Assertion~\textup{(3)} is immediate for $\ell=0$, and for $\ell\ge1$ follows from~\eqref{eq:primitive-coords} and~\eqref{eq:rectangle-transfer} by iterating Lemma~\ref{lem:free}, since the excluded denominator intervals cover $(\lambda_c q_0,\lambda_c q']$.
\end{proof}

\section{Boundary geometry and lattice selection}\label{sec:selection}
In this section we locally parametrize $\partial D_\sigma K$ by a concave function and select lattices from the iterated families of Lemma~\ref{lem:iteration} satisfying the strip estimate~\eqref{eq:strip} up to a prescribed height. In Section~\ref{sec:prescription}, these estimates will be used to prescribe a best approximation.

\subsection{Boundary geometry}\label{subsec:boundary-geometry}
For $1\le\sigma\le3/2$ and $z\in[-k_-/2,k_-/2]^{d-1}$, set
\begin{equation}\label{eq:Sigma}
 f_\sigma(z)=\max\{t\in\R:(z,t)\in D_\sigma K\}\quad\text{and}\quad
 \Psi_\sigma(z)=(z,f_\sigma(z)).
\end{equation}
Then $f_\sigma$ is concave and its graph lies in $\partial D_\sigma K$. For fixed $\sigma$ we write $f=f_\sigma$ and $\Psi=\Psi_\sigma$. Since $[-k_-,k_-]^d\subset K\subset[-k_+,k_+]^d$ and $1\le\sigma\le3/2$, we have
\[
 k_-\le f(z)\le(3/2)^{w_d}k_+.
\]
By concavity and these bounds, the functions $f_\sigma$ are uniformly Lipschitz on $[-k_-/4,k_-/4]^{d-1}$. Let $L_K\ge1$ be a common Lipschitz constant. For $z_0\in(-k_-/4,k_-/4)^{d-1}$, the set
\[
 \partial f(z_0)=\bigl\{\eta\in\R^{d-1}:f(z)\le f(z_0)+\eta\cdot(z-z_0)\text{ for all }z\in[-k_-/4,k_-/4]^{d-1}\bigr\}
\]
is nonempty, convex, and compact, with $\|\eta\|_2\le L_K$ for all $\eta\in\partial f(z_0)$.

Choose $\delta_*>0$ sufficiently small that
\begin{equation}\label{eq:V-cube}
 \delta_*\le\frac{k_-}{32}\qquad\text{and}\qquad
 (1+L_K)\sqrt{d-1}\,\delta_*\le\tfrac14 w_d k_-.
\end{equation}
Fix a closed coordinate cube $V\subset[-\delta_*,\delta_*]^{d-1}$ of half-width $\delta_V>0$, depending only on $\wt$ and $K$. Its center need not be the origin (see Remark~\ref{rem:curvature}). Then $\|\Psi(z)\|_\infty\le\frac32 k_+$ on $V$. For every $z_0,z\in V$ and $\eta\in\partial f(z_0)$, the bound $\|\eta\|_2\|z\|_2\le\frac14 w_d k_-$ gives
\begin{equation}\label{eq:support}
 (-\eta,1)\cdot\Psi(z)\ge\frac12 k_-.
\end{equation}
For $z,z_0\in V$, $\eta\in\partial f(z_0)$, and $Z=(Z',Z_d)\in\R^{d-1}\times\R$, we have
\[
 Z_d\bigl(f(z)-\eta\cdot z\bigr)=Z\cdot\Psi(z)-(Z'+Z_d \eta)\cdot z.
\]
Using~\eqref{eq:support} to bound $|Z_d|$, and writing $Z=Z_d(-\eta,1)+(Z'+Z_d \eta,0)$, we obtain
\begin{equation}\label{eq:zero}
 \|Z\|_2\ll|Z\cdot\Psi(z)|+\max_{1\le i<d}|Z_i+Z_d \eta_i|.
\end{equation}

\begin{lemma}\label{lem:shell}
For $\delta_*$ sufficiently small there exists $b=b(\wt,\|\cdot\|)>0$ such that whenever $0<\varepsilon\le1/2$, $\sigma=1+\varepsilon/2$, $z\in V$ and $Y\in B_2(\Psi(z),b\varepsilon)$, we have
\[
 \begin{aligned}
 \|D_{1/s}Y\|&>1 &&\text{for }0<s\le1,\\
 \|D_{1/s}Y\|&<1 &&\text{for }s\ge1+\varepsilon.
 \end{aligned}
\]
\end{lemma}
\begin{proof}
Put $s_0=(k_-/(2k_+))^{1/w_d}$ and $a=s_0^{w_1}k_-/4$. For $s\ge s_0$ and $z\in[-a,a]^{d-1}$, define $f_s$ as in~\eqref{eq:Sigma}. Writing $D_s'=\operatorname{diag}(s^{w_1},\ldots,s^{w_{d-1}})$, we have
\[
 f_s(z)=s^{w_d}f_1(D_{1/s}'z)\ge s_0^{w_d}k_-\eqqcolon m.
\]
Since $w_{d-1}\ge w_d$, the quantity $s^{w_d}\|D_{1/s}'\|_{\mathrm{op}}$ is bounded for $s\ge s_0$. Thus the functions $f_s$ have a common Lipschitz constant $L$ on this cube.

Choose $\delta_*$ so that
\[
 \delta_*\le a/2\qquad\text{and}\qquad L\sqrt{d-1}\,\delta_*\le\tfrac12 mw_d.
\]
For $s_0\le s_1<s_2$, put $\lambda=s_2/s_1$ and $z'=D_{1/\lambda}'z$. For $z\in V$ we have
\[
 f_{s_2}(z)=\lambda^{w_d}f_{s_1}(z'),\qquad
 \|z'-z\|_2\le\sqrt{d-1}\,\delta_*\log\lambda.
\]
It follows that
\begin{align*}
 f_{s_2}(z)-f_{s_1}(z)
 &=(\lambda^{w_d}-1)f_{s_1}(z')+f_{s_1}(z')-f_{s_1}(z)\\
 &\ge\bigl(mw_d-L\sqrt{d-1}\,\delta_*\bigr)\log\lambda
 \ge\tfrac12 mw_d\log\lambda.
\end{align*}
In particular,
\[
 \begin{aligned}
 f_\sigma(z)-f_s(z)&\gg\varepsilon &&\text{for }s_0\le s\le1,\\
 f_s(z)-f_\sigma(z)&\gg\varepsilon &&\text{for }s\ge1+\varepsilon.
 \end{aligned}
\]
For $s\ge s_0$, we have $[-4a,4a]^d\subset D_sK$. By convexity, for $u\in[-a,a]^{d-1}$ and $t>0$, the point $(u,t)$ lies in $\operatorname{int}(D_sK)$ if $t<f_s(u)$ and outside $D_sK$ if $t>f_s(u)$. The two vertical gaps and the common Lipschitz bound give the assertion for $s\ge s_0$ upon taking $b$ sufficiently small. For $0<s<s_0$, the last coordinate of every point of $D_sK$ is at most $s^{w_d}k_+<k_-/2$, whereas $f_\sigma(z)\ge k_-$.
\end{proof}

\subsection{Strip sections}\label{subsec:strips}
Recall that $r=c^{1/d}$. For $0<\theta<1$ and $R\ge4$ set
\begin{equation}\label{eq:strip-params}
 \rho=r^\theta,\qquad T=2R^{1+w_1},\qquad \Theta=\rho T^2.
\end{equation}
At level $j\ge0$, subdivide $V$ into a family $\mathcal I_j$ of congruent closed coordinate rectangles with half-widths
\begin{equation}\label{eq:subdiv-scales}
 \ell_{i,j}=\delta_V 2^{-\lfloor j(1+w_i)\log_2 R\rfloor}
 \in[\delta_V R^{-j(1+w_i)},2\delta_V R^{-j(1+w_i)})\qquad(1\le i<d).
\end{equation}
These subdivisions are nested. In particular, $\ell_{i,j-1}/\ell_{i,j}\le T$ for $j\ge1$, and $\ell_{i,j+m}/\ell_{i,j}<2R^{-m(1+w_{d-1})}$ for $m\ge1$. We put $\ell_j=\max_{i<d}\ell_{i,j}=\ell_{d-1,j}$.
The number of rectangles at level $j$ is
\[
 \#\mathcal I_j=\prod_{i=1}^{d-1}\frac{\delta_V}{\ell_{i,j}}\asymp R^{(d-w_d)j}.
\]

For $v_0=(p_0,q_0)\in\Q_c$, put $x(z)=\widehat v_0+q_0^{-1}D_{c/q_0}\Psi(z)$ for $z\in V$. For each $(p,q)\in\Z^d\times\N$ with $h=q/q_0\ge1$, there is a primitive vector $(r^{-1}Z,k)\in\Lambda(\widehat v_0,q_0)^*$ such that
\[
 \|rD_{q/c}(qx(z)-p)\|_\infty<\rho\quad\Longrightarrow\quad
 |k-Z\cdot\Psi(z)|<d\rho/h
\]
(see~\eqref{eq:contact}).
For $I\in\mathcal I_j$, $Z\in\R^d$, $k\in\R$ and $h\ge1$, define
\begin{equation}\label{eq:Eh}
 E_h(Z,k,I)=\{z\in I:|k-Z\cdot\Psi(z)|\le 2d\rho/h\}.
\end{equation}
The factor $2$ allows us to compare denominators in the same dyadic interval.

\begin{lemma}\label{lem:rel-boundary}
Let $I\subset\R^{d-1}$ be a closed coordinate rectangle with half-widths $\ell_i>0$, and let $G\colon I\to\R$ be continuous and concave. For $b\in\R$ and $\delta\ge0$, set $E=\{z\in I:|G(z)-b|\le\delta\}$. If $I$ is partitioned into congruent subrectangles of half-widths at most $\tau_0\ell_i$ ($\tau_0\in(0,1)$), then the fraction of subrectangles meeting $\partial E$ is $O_d(\tau_0)$, and the fraction meeting $E$ is $\vol_{d-1}(E)/\vol_{d-1}(I)+O_d(\tau_0)$.
\end{lemma}
\begin{proof}
Since $G$ is continuous and concave on $I$, the sets $S_1=\{z\in I:G(z)\ge b-\delta\}$ and $S_2=\{z\in I:G(z)>b+\delta\}$ are convex subsets of $I$, with $S_1$ compact and $E=S_1\setminus S_2$. Let $K_2=\overline{S_2}$. By convexity, $\operatorname{int}K_2=\operatorname{int}S_2\subset S_2$, so $\operatorname{int}S_1\setminus K_2\subset\operatorname{int}E$ and $\partial E=E\setminus\operatorname{int}E\subset\partial S_1\cup\partial K_2$. By affine rescaling we reduce to $I=[-1,1]^{d-1}$, where each subrectangle has side lengths at most $t\coloneqq2\tau_0$. We may assume $t<1$, the claim being trivial otherwise.

For any compact convex set $K_0\subset[-1,1]^{d-1}$, every subrectangle meeting $\partial K_0$ is contained in
\[
 \bigl\{z\in[-1,1]^{d-1}:(z+[-t,t]^{d-1})\cap\partial K_0\ne\varnothing\bigr\}\subset(K_0+[-t,t]^{d-1})\setminus K_{-2t},
\]
where $K_{-2t}=\{u\in K_0:u+[-2t,2t]^{d-1}\subset K_0\}$. In forming the two sets on the right, we successively add $[-t,t]e_i$ or erode by $[-2t,2t]e_i$ in each coordinate. All intermediate sets are convex subsets of $[-2,2]^{d-1}$. At the $i$th step the length of each section parallel to $e_i$ changes by at most $4t$, so Fubini's theorem gives $\vol_{d-1}((K_0+[-t,t]^{d-1})\setminus K_{-2t})\ll_d t$. Applying this to $K_0=S_1$ and (when $S_2\ne\varnothing$) $K_0=K_2$, and using that the subrectangles have equal volumes, we see that the fraction meeting $\partial E$ is $O_d(\tau_0)$. Every other subrectangle is connected and disjoint from $\partial E$, so it lies wholly in $E$ or in $I\setminus E$, yielding the second bound.
\end{proof}

Suppose that $E_h=E_h(Z,k,I)$ occupies at least an $R^{-1}$-fraction of $I\in\mathcal I_j$. Partition $I$ into congruent coordinate rectangles of half-widths $t_i\le\ell_{i,j}/(C_d R)$. Applying Lemma~\ref{lem:rel-boundary} to $Z\cdot\Psi$ or its negative, we see that for $C_d$ large enough the rectangles meeting $\partial E_h$ occupy less than an $R^{-1}$-fraction of $I$. Thus some rectangle $J$ lies entirely in $E_h$. At its center $z_J$, for any $\eta_J\in\partial f(z_J)$, the supporting plane inequality gives
\begin{equation}\label{eq:inner-box}
 t_i|Z_i+Z_d\eta_{J,i}|
 \le\max_\pm|Z\cdot(\Psi(z_J\pm t_i e_i)-\Psi(z_J))|\le\frac{4d\rho}{h}
 \qquad(i<d).
\end{equation}

To measure these tangential components at the scale of $I$, fix $\gamma\in(2,3)$ and set
\begin{equation}\label{eq:F}
 F_h(Z,I)=h\Bigl(\min_{z\in I,\ \eta\in\partial f(z)}\max_{1\le i<d}\ell_{i,j}|Z_i+Z_d \eta_i|+|Z_d|\ell_j^\gamma\Bigr).
\end{equation}
The minimum exists by compactness. The last term ensures that $F_h(Z,V)\gg h\|Z\|_2$ (see Lemma~\ref{lem:grid-props}).

\subsection{Selecting a lattice}\label{subsec:dual-count}
\begin{proposition}\label{prop:prep}
There exists $R_1=R_1(\wt,\|\cdot\|)\ge4$ such that for every $\gamma\in(2,3)$, $\theta\in(0,1)$, $R\ge R_1$, and $D>0$ satisfying $Dw_d>1$ and $D(1-w_1)\ge1+2w_d$, the following holds for all sufficiently small $r>0$, every $1\le\sigma\le3/2$, and every $H\ge2$. Set
\[
 n=\lceil D\log H/\log(2A)\rceil.
\]
For every $\Lambda\in\K$, at least $\frac34 N_A^n$ vectors $v\in\mathcal F_n(\Lambda)$ satisfy the following condition. For every $Z\in\R^d$, $k\in\Z$, and $h\in[1,H]$ with $(r^{-1}Z,k)\in(\Lambda_v)^*_{\mathrm{prim}}$ and $|Z_i|\le rh^{w_i}$ for $1\le i\le d$, one has
\begin{equation}\label{eq:strip}
 F_h(Z,I)>\Theta\quad\Longrightarrow\quad \vol_{d-1}\bigl(E_h(Z,k,I)\bigr)<R^{-1}\vol_{d-1}(I)
\end{equation}
for all $j\ge0$ and $I\in\mathcal I_j$. The choice of $v$ may depend on $\sigma$ and $H$. The smallness threshold on $r$ may depend on $\gamma,\theta,R,D$ and is uniform in $\sigma,H$, and $\Lambda$.
\end{proposition}

\begin{remark}\label{rem:curvature}
For the supremum norm we have $f_\sigma=\sigma^{w_d}$. Put $P_I=\max_{i<d}\ell_{i,j}|Z_i|$. Slicing parallel to a coordinate axis gives
\[
 \frac{\vol_{d-1}(E_h)}{\vol_{d-1}(I)}\le\frac{2d\rho}{hP_I}\quad(P_I>0),
 \qquad F_h=h(P_I+|Z_d|\ell_j^\gamma).
\]
For $Z=\sigma^{-w_d}e_d$ and $k=1$ we have $E_h=I$ while $F_h\to\infty$ as $h\to\infty$. For $r=\sigma^{-w_d}/m$ with an integer $m\ge2$, we have
\[
 (r^{-1}Z,k)=(me_d,1)\in(\Z^{d+1})^*_\mathrm{prim}
 \qquad\text{and}\qquad |Z_d|\le rh^{w_d}\quad(h\ge m^{1/w_d}).
\]
Since $\Z^{d+1}\in\K$, the strip estimate need not hold for every lattice in $\K$. For the supremum norm the proof of Proposition~\ref{prop:prep} is given entirely in this section, and Appendix~\ref{app:geometry} may be omitted.

For the $\ell^p$ norm with $1<p<\infty$, one can choose a closed cube $V\subset(0,\delta_*)^{d-1}$ on which~\eqref{eq:strip} holds without lattice selection. Indeed, on $V$ we have
\[
 f_\sigma(z)^p=\sigma^{pw_d}\Bigl(1-\sum_{i<d}\sigma^{-pw_i}z_i^p\Bigr),
 \qquad -\partial_{d-1}^2 f_\sigma(z)\ge\kappa>0
\]
uniformly in $\sigma$. If $E_h$ occupies at least an $R^{-1}$-fraction of $I$, take $m=\lceil C_dR\rceil$ subdivisions per side in~\eqref{eq:inner-box}. A second difference on $J$ in the direction $e_{d-1}$ gives $\kappa h|Z_d|(\ell_j/m)^2\le8d\rho$. Since $\gamma>2$, this and~\eqref{eq:inner-box} give $F_h\ll\rho R^2=o(\Theta)$ as $R\to\infty$.
\end{remark}

\begin{proof}[Proof of Proposition~\ref{prop:prep}]
Call $h\ge1$ exceptional for $\Lambda'\in\K$ if~\eqref{eq:strip} fails on some $I\in\mathcal I_j$ for a primitive vector $(r^{-1}Z,k)\in(\Lambda')^*$ with $|Z_i|\le rh^{w_i}$ for all $i$.

For $h_0>1$ and integers $s\ge0$ set
\[
 u_s=2^s h_0,\qquad n_s=\left\lceil\frac{D\log u_s}{\log(2A)}\right\rceil.
\]
Let $p_{s,m}(\Lambda)$ be the proportion of $v\in\mathcal F_m(\Lambda)$ for which some $h\in[u_s,2u_s)$ is exceptional for $\Lambda_v$. We show in Section~\ref{subsec:single-range} that for $R\ge R_1$ and all sufficiently small $r$, we may take $h_0=c_h r^{-1/w_d}$ with $c_h>0$ so that no $h<h_0$ is exceptional for any $\Lambda'\in\K$ and, for some $\xi>0$,
\begin{equation}\label{eq:single-range}
 \sup_{\Lambda\in\K}p_{s,n_s}(\Lambda)\ll_{\gamma,R,D}r^\xi 2^{-s\xi}
 \qquad(s\ge0).
\end{equation}
The constants and the threshold for $r$ are uniform in $\sigma$ and $s$.

For $u_s\le H$ we have $n_s\le n$. By Lemma~\ref{lem:iteration}\textup{(2)}, among the $N_A^{n_s}$ descendants at level $n$ of each $v\in\mathcal F_{n-n_s}(\Lambda)$, the proportion with an exceptional height in $[u_s,2u_s)$ is $p_{s,n_s}(\Lambda_v)$. Thus
\begin{equation}\label{eq:failure-average}
 p_{s,n}(\Lambda)=\frac{1}{N_A^{n-n_s}}
 \sum_{v\in\mathcal F_{n-n_s}(\Lambda)} p_{s,n_s}(\Lambda_v).
\end{equation}
Since $\Lambda_v\in\K$ for every such $v$, it follows from~\eqref{eq:single-range} that the proportion with an exceptional height in $[1,H]$ is at most
\[
 \sum_{s:\,u_s\le H}p_{s,n}(\Lambda)
 \le C_{\gamma,R,D} r^\xi\sum_{s\ge0}2^{-s\xi}<\tfrac14
 \qquad\text{for small $r$, uniformly in $H$.}\qedhere
\]
\end{proof}

\subsection{Counting exceptional descendants}\label{subsec:single-range}

\begin{proof}[Proof of~\eqref{eq:single-range}]
Suppose that~\eqref{eq:strip} fails at height $h$ on $I\in\mathcal I_j$, with $k\in\Z$ and $|Z_i|\le rh^{w_i}$ for $1\le i\le d$. Apply~\eqref{eq:inner-box} with $t_i=\ell_{i,j}/\lceil C_dR\rceil$. The tangential term in $F_h$ is $O(\rho R)$, so for $R$ sufficiently large
\begin{equation}\label{eq:large-normal}
 h|Z_d|\ell_j^\gamma>\Theta/2,\qquad
 R^{\gamma(1+w_{d-1})j}\ll rh^{1+w_d}/\Theta.
\end{equation}
Indeed, the second bound follows from $|Z_d|\le rh^{w_d}$ and~\eqref{eq:subdiv-scales}. At the center $z_J$ in~\eqref{eq:inner-box} we have
\[
 |k-Z\cdot\Psi(z_J)|+\|Z'+Z_d\eta_J\|_\infty
 \ll\frac{\rho R}{h\ell_{1,j}}\ll \frac{\rho R}{\Theta}|Z_d|,
\]
since $\gamma(1+w_{d-1})>2>1+w_1$ gives $\ell_j^\gamma\ll\ell_{1,j}$ uniformly in $\gamma$. By~\eqref{eq:zero}, $\|Z\|_2\ll |k|+(\rho R/\Theta)|Z_d|$. Since $\rho R/\Theta\to0$ as $R\to\infty$, we obtain $\|Z\|_2\ll|k|$. Conversely, the bounds on $\Psi$ and $\eta_J$ give $|k|\ll\|Z\|_2\ll|Z_d|$. As $Z_d\ne0$ and $k$ is integral,
\begin{equation}\label{eq:k-size}
 1\le |k|\asymp\|Z\|_2\asymp |Z_d|\le rh^{w_d}.
\end{equation}
In particular, $h\ge h_0=c_h r^{-1/w_d}$ for some $c_h>0$. All lower bounds on $R$ here depend only on $\wt$ and $K$.

Fix $s\ge0$, write $u=u_s$, and put
\[
 \omega=\rho/u,\qquad M=(ru^{1+w_d}/\rho)^{1/(\gamma(1+w_{d-1}))}.
\]
Then $M\ge1$ for small $r$. For $k\in\Z\setminus\{0\}$, let $\mathcal Z_k$ be the closure of the set of all $Z\in\R^d$ such that, for some $u\le h<2u$ and some $I\in\mathcal I_j$, we have $|Z_i|\le rh^{w_i}$ for all $i$ and~\eqref{eq:strip} fails. By~\eqref{eq:large-normal}, every such $j$ satisfies $R^j\ll M$. We claim that for every fixed $C\ge1$,
\begin{equation}\label{eq:Z-volume}
 \vol_d\bigl(\mathcal Z_k+[-C\omega,C\omega]^d\bigr)
 \ll_{R,C}\omega^d M^{2(d-w_d)}.
\end{equation}

For the supremum norm, $f_\sigma=\sigma^{w_d}$ and $\eta_J=0$. Thus~\eqref{eq:inner-box} and $z_J\in E_h(Z,k,I)$ give
\[
 |Z_i|\ll_R\omega M^{1+w_i}\quad(i<d),\qquad
 |k-\sigma^{w_d}Z_d|\ll_R\omega M^{1+w_1}.
\]
This box is independent of $j$ and $I$. Since $\sum_{i<d}(1+w_i)=d-w_d\ge1+w_1$, enlarging the box by $C\omega$ in each direction gives~\eqref{eq:Z-volume}. For general $K$ we prove~\eqref{eq:Z-volume} in Appendix~\ref{app:dual}.

Fix $\Lambda\in\K$ and put
\[
 \ell=n_s,\qquad \lambda_0=A^\ell,\qquad S=(2A)^\ell.
\]
Then $u^D\le S<2Au^D$ and, since $Dw_d>1$, for sufficiently small $r$ we have
\[
 \lambda_0^{w_d}\ge u^{Dw_d\log A/\log(2A)}\ge u.
\]
For a fixed integer $k$ with $1\le |k|\ll ru^{w_d}$, we count pairs $(v,\varphi)$ with $v=(z,\lambda)\in\mathcal F_\ell(\Lambda)$ and $\varphi=(y,t)\in\Lambda^*_{\mathrm{prim}}$ satisfying
\begin{equation}\label{eq:exception-pair}
 Z=rD_\lambda^{-1}y\in\mathcal Z_k,\qquad \varphi\cdot v=\lambda(t-y\cdot X_v)=k.
\end{equation}
By~\eqref{eq:transport}, every $v$ for which~\eqref{eq:strip} fails with this $k$ at some height $u\le h<2u$ occurs in at least one such pair. By Lemma~\ref{lem:iteration}, $\lambda_0\le\lambda\le S$ and $X_v\in U$. Since $\|Z\|_2\asymp|k|$ on $\mathcal Z_k$ by~\eqref{eq:k-size} and continuity,
\[
 r^{-1}|k|\ll\|y\|_2\ll r^{-1}S^{w_1}|k|,\qquad |t|\ll\|y\|_2.
\]

We group the pairs according to the height $\lambda$ of $v$ so that, for fixed $y$, $rD_\lambda^{-1}y$ varies by $O(\omega)$ within each group. Put $\Delta=\omega/|k|$ and partition $[\lambda_0,S]$ into the intervals
\[
 J_b=(b e^{-\Delta},b]\cap[\lambda_0,S],\qquad b=S e^{-m\Delta},\quad m=0,1,\ldots,\quad b\ge\lambda_0.
\]
Let $N_b$ be the number of pairs in~\eqref{eq:exception-pair} with $\lambda\in J_b$ and $\mathcal Y_b$ the set of their dual vectors. Since $|k|\ll ru^{w_d}$, $S\ge u^D$, and $D(1-w_1)\ge1+2w_d$, for every $\varphi\in\mathcal Y_b$ we have
\[
 \frac{\|\varphi\|_2}{S\Delta}
 \ll\frac{u|k|^2}{r\rho S^{1-w_1}}
 \ll\frac r\rho\frac{u^{1+2w_d}}{S^{1-w_1}}\le\frac r\rho=o(1).
\]
Thus $\|\varphi\|_2\le\gamma_0^{d-1}S\Delta$ for small $r$, uniformly in $b$. Since $\|z\|_\infty\le S/2$ and $|J_b|\le S\Delta\le S$, we may apply Lemma~\ref{lem:affine} with
\[
 \tau=\gamma_0,\qquad R_z=S,\qquad R_h=S\Delta,\qquad J=J_b.
\]
Put $E_b=\pi(\mathcal Y_b)+[-D_0,D_0]^d$, where $D_0=C_d/\gamma_0$ as in Lemma~\ref{lem:affine}. For each pair counted by $N_b$ we have $e^{-\Delta}<\lambda/b\le1$, so for every $\tilde y\in y+[-D_0,D_0]^d$,
\begin{align*}
 \|rD_b^{-1}\tilde y-Z\|_\infty
 &\le r\|D_b^{-1}(\tilde y-y)\|_\infty+\|(D_{\lambda/b}-I_d)Z\|_\infty\\
 &\ll r\lambda_0^{-w_d}D_0+\Delta|k|\ll r/u+\omega\ll\omega.
\end{align*}
Hence, for some fixed $C\ge1$,
\[
 E_b\subset r^{-1}D_b\bigl(\mathcal Z_k+[-C\omega,C\omega]^d\bigr).
\]
Since $\det(r^{-1}D_b)=r^{-d}b$, combining~\eqref{eq:pair-count} and~\eqref{eq:Z-volume} gives
\begin{equation}\label{eq:bin-mass}
 N_b\ll S^d\Delta\,\vol_d(E_b)
 \ll_R S^d\Delta\,r^{-d}b\,\omega^d M^{2(d-w_d)}.
\end{equation}
Each pair contributes to exactly one $N_b$, even if the same $\varphi$ occurs for several $b$. Summing~\eqref{eq:bin-mass} over $b$, we obtain
\[
 \sum_b N_b
 \ll_R r^{-d}S^d\omega^d M^{2(d-w_d)}\Delta\sum_b b
 \ll_R r^{-d}S^{d+1}\omega^d M^{2(d-w_d)},
\]
where we used $\sum_b b\le S/(1-e^{-\Delta})\ll S/\Delta$.

Summing over the $O(ru^{w_d})$ choices of $k$ and dividing by $N_A^\ell=S^{d+1-\varepsilon_A}$ gives
\begin{align*}
 p_{s,\ell}(\Lambda)
 &\ll_R S^{\varepsilon_A}r^{1-d}u^{w_d}\omega^d M^{2(d-w_d)}\\
 &=S^{\varepsilon_A}r^{1-d+a}\rho^{d-a}u^{w_d-d+(1+w_d)a},
\end{align*}
where $a$ satisfies
\[
 a=\frac{2(d-w_d)}{\gamma(1+w_{d-1})}
 <\frac{d-w_d}{1+w_d}\le d(1-w_d).
\]
Here we used $\gamma>2$ and $w_d\le1/d$. Substituting $u=2^s c_h r^{-1/w_d}$ and using $\rho^{d-a}\le1$ yields
\[
 p_{s,\ell}(\Lambda)\ll_R S^{\varepsilon_A}
 r^{(d(1-w_d)-a)/w_d}\,2^{-s(d-w_d-(1+w_d)a)}.
\]
Since $S<2Au^D$ and $\log h_0\asymp\log A$, \eqref{eq:branch-exponent} gives $S^{\varepsilon_A}\ll_D 2^{sD\varepsilon_A}$. Thus~\eqref{eq:single-range} holds uniformly in $s,\sigma$ and $\Lambda$ for all sufficiently small $r$, with
\[
 \xi=\min\left\{\frac{d(1-w_d)-a}{w_d},\ \frac{d-w_d-(1+w_d)a}{2}\right\}>0,
\]
since $D\varepsilon_A\to0$ as $r\downarrow0$.
\end{proof}

\section{Prescribing a best approximation}\label{sec:prescription}

For $x\in\R^d$ and $u=(p,q)\in\Z^d\times\N$, define
\[
 \mathcal A(x,u)=\inf\bigl\{t>0:\|D_{1/t}(qx-p)\|\le1\bigr\}.
\]
By continuity, for every $t>0$,
\begin{equation}\label{eq:A-level}
 \mathcal A(x,u)>t\quad\Longleftrightarrow\quad
 \|D_{1/s}(qx-p)\|>1\quad\text{for all }0<s\le t.
\end{equation}
Since $K\subset[-k_+,k_+]^d$ and $\|D_{1/s}(qx-p)\|_\infty$ is nonincreasing in $s$, we have
\begin{equation}\label{eq:threshold}
 \|D_{1/t}(qx-p)\|_\infty>k_+\quad\Longrightarrow\quad\mathcal A(x,u)>t.
\end{equation}
For the supremum norm, $\mathcal A(x,u)=\|qx-p\|_{\wt}$.

We call $u\in\Z^d\times\N$ a \emph{best approximation} of $x$ if, for every $u'\in\Z^d\times\N$,
\[
 \begin{aligned}
 \mathcal A(x,u)&<\mathcal A(x,u') &&\text{if } |u'|<|u|,\\
 \mathcal A(x,u)&\le \mathcal A(x,u') &&\text{if } |u'|=|u|.
 \end{aligned}
\]
Since $\mathcal A(x,nu')\ge\mathcal A(x,u')$ for every integer $n\ge1$, every best approximation is primitive.

\begin{samepage}
\begin{proposition}\label{prop:prescription}
There exists $\chi=\chi(\wt)>0$ such that the following holds for all sufficiently small $c>0$. For every $v\in\Q_c$ and $0<\varepsilon\le1/2$, there exist $v'=(p',q')\in\Q_c$ and $v_0=(p_0,q_0)\in\Q$ such~that
\[
 B(v')\subset B(v_0)\subset B(v),\qquad |v|<q_0<q',\qquad \frac{q'}{|v|}\ll_c\varepsilon^{-\chi}.
\]
For every $x\in B(v')$, we have
\[
 q\mathcal A(x,(p,q))>c\qquad\text{for all }p\in\Z^d\text{ and integers }\lambda_c|v|<q\le\lambda_c q'.
\]
Moreover, $v_0$ is a best approximation of $x$ satisfying
\[
 c<q_0\mathcal A(x,v_0)<(1+\varepsilon)c,
\]
and for every $t\ge(1+\varepsilon)c$ we have
\[
 \|D_{q_0/t}(q_0x-p_0)\|<1.
\]
\end{proposition}
\end{samepage}

We first show how~\eqref{eq:strip} gives a lower bound for the approximation errors at a suitable point of $B(v_0)$. We then use Propositions~\ref{prop:prep} and~\ref{prop:return} to choose $v_0$ and $v'$, respectively.

\subsection{A uniform lower bound for the approximation errors}\label{subsec:buffer}

Let $1\le\sigma\le3/2$, and define $\Psi=\Psi_\sigma$ on $V$ by~\eqref{eq:Sigma} and~\eqref{eq:V-cube}. Recall that $r=c^{1/d}$. With $\rho,T,\Theta$ as in~\eqref{eq:strip-params} and the subdivisions $\mathcal I_j$ of $V$ into rectangles of half-widths $\ell_{i,j}$ in~\eqref{eq:subdiv-scales}, set
\begin{equation}\label{eq:Hc}
 H_c=\frac{\gamma_0}{8k_+r}\ge1,
\end{equation}
taking $c$ sufficiently small.
For $v_0=(p_0,q_0)\in\Q$ with $\Lambda=\Lambda(\widehat v_0,q_0)\in\K$, set
\begin{equation}\label{eq:boundary-param}
 x(z)=\widehat v_0+q_0^{-1}D_{c/q_0}\Psi(z)\quad\text{and}\quad N_0=\lceil H_cq_0\rceil.
\end{equation}
For $z\in V$ and small $r$, we have $r\Psi(z)\in U$, so $x(z)\in B(v_0)$ by~\eqref{eq:rectangles}. More generally, let $x=\widehat v_0+(rq_0)^{-1}D_{c/q_0}X$ with $\|X\|_\infty\le2k_+r$. For $(p,q)\in\Z^{d+1}\setminus\Z v_0$ with $0\le q<N_0$, primitivity of $v_0$ and~\eqref{eq:normalized-farey} give $rD_{q_0/c}(q\widehat v_0-p)\in\pi(\Lambda)\setminus\{0\}$. Since $q<H_cq_0$, Proposition~\ref{prop:return} gives
\begin{equation}\label{eq:below-window}
 \|rD_{q_0/c}(qx-p)\|_\infty\ge\gamma_0-\frac q{q_0}\|X\|_\infty>\gamma_0-2k_+rH_c=\frac{3\gamma_0}{4}.
\end{equation}

\begin{proposition}\label{prop:buffer}
There exist $\gamma\in(2,3)$ and $\theta\in(0,w_d/(1+w_1))$, depending only on $\wt$, and $R=R(\wt,\|\cdot\|)\ge R_1$ such that the following holds for all sufficiently small $c>0$. Fix $1\le\sigma\le3/2$ and $v_0=(p_0,q_0)\in\Q$ with $\Lambda=\Lambda(\widehat v_0,q_0)\in\K$. With $x(z)$ and $N_0$ as in~\eqref{eq:boundary-param}, let $N\ge N_0$ be an integer. Suppose that~\eqref{eq:strip} holds for all $Z\in\R^d$, $k\in\Z$, and $h\in[H_c,N/q_0]$ with $(r^{-1}Z,k)\in\Lambda^*_{\mathrm{prim}}$ and $|Z_i|\le rh^{w_i}$ for $1\le i\le d$, and all $I\in\mathcal I_j$ with $j\ge0$. Then there exists $z_*\in V$ such that
\begin{equation}\label{eq:window-margin}
 \|rD_{q/c}(qx(z_*)-p)\|_\infty\ge\rho
\end{equation}
for every $p\in\Z^d$ and every integer $N_0\le q\le N$. The smallness threshold on $c$ is independent of $N$, $v_0$, and $\sigma$.
\end{proposition}

Fix $0<\alpha<1$. For each level-$j$ rectangle $I$, consider the condition
\begin{equation}\label{eq:osc-condition}
 \diam\Bigl(\bigcup_{z\in I}\partial f(z)\Bigr)\le C_*\ell_j^\alpha
 \qquad(I\in\mathcal I_j).
\end{equation}
Choose $C_*\ge1$ large enough that $V$ satisfies~\eqref{eq:osc-condition} uniformly in $\sigma$. For the supremum norm $\partial f(z)=\{0\}$, so every rectangle satisfies~\eqref{eq:osc-condition}. More generally, if $\nabla f$ is uniformly Lipschitz on $V$, then $\diam\nabla f(I)\ll\ell_j$ and a fixed $C_*$ works at every level. For general $K$, the fraction of level-$j$ rectangles failing~\eqref{eq:osc-condition} is $O(R^{-j(1-\alpha)(1+w_{d-1})})$ by~\eqref{eq:geomcount} in Appendix~\ref{app:oscillation}.

Choose $\theta$ and $\beta$, depending only on $\wt$, so that
\begin{equation}\label{eq:theta}
 0<\theta<\frac{w_d}{1+w_1},\qquad 0\le\beta<\frac{\theta}{16d}.
\end{equation}
For the supremum norm we may take $\beta=0$ with any $0<\alpha<1$ and $2<\gamma<3$. For general $K$, fix $\theta$ first and choose $\alpha<1$ sufficiently close to $1$ and $\gamma>2$ sufficiently close to $2$ that
\[
 \beta=\frac{\gamma-1-\alpha}{\gamma-1}<\frac{\theta}{16d}.
\]

In the proof of Proposition~\ref{prop:buffer}, assume that $R\ge R_1$ and $2R^{-(1-\alpha)(1+w_{d-1})}\le1$. We shall fix $R$ in Section~\ref{subsec:counting}. All smallness conditions on $r$ may depend on $R$ but are uniform in $N,v_0,\sigma$ and in the choice of levels and rectangles.

\subsection{The first level of exclusion}\label{subsec:exclusion}
For $v=(p,q)\in\Z^d\times\N$, define the open rectangle $\Delta(v)$ and the finite set $\mathcal V_N$ by
\[
\begin{aligned}
 \Delta(v)&=\{x\in\R^d:\|rD_{q/c}(qx-p)\|_\infty<\rho\}=\widehat v+\rho(rq)^{-1}D_{c/q}(-1,1)^d,\\
 \mathcal V_N&=\{v=(p,q)\in\Z^d\times\N:N_0\le q\le N,\ \Delta(v)\cap x(V)\ne\varnothing\}.
\end{aligned}
\]
Notice that for any $v=(p,q)\in\Z^d\times\N$, $x\in\Delta(v)$, and $a\in\R^d$ with $\|r^{-1}D_{c/q}a\|_\infty\le1$, writing $qx-p=r^{-1}D_{c/q}\xi$ with $\|\xi\|_\infty<\rho$ gives
\begin{equation}\label{eq:hyperplane-approx}
 |a\cdot(qx-p)|=\bigl|(r^{-1}D_{c/q}a)\cdot\xi\bigr|<d\rho.
\end{equation}
For each $v=(p,q)\in\mathcal V_N$ (which need not be primitive), fix $(a_v,b_v)\in(\Z^{d+1})_\mathrm{prim}$ satisfying~\eqref{eq:minkowski-hyperplane}, and put
\begin{equation}\label{eq:hZk}
 h_v=q/q_0\in[H_c,N/q_0],\qquad Z_v=D_{c/q_0}a_v,\qquad k_v=q_0b_v-a_v\cdot p_0.
\end{equation}
By~\eqref{eq:scaled-dual}, $(r^{-1}Z_v,k_v)\in\Lambda^*_\mathrm{prim}$ with $k_v\in\Z$. For $z\in V$, \eqref{eq:boundary-param} and~\eqref{eq:hZk} give
\begin{equation}\label{eq:pairing-identity}
 q_0(b_v-a_v\cdot x(z))=k_v-Z_v\cdot\Psi(z).
\end{equation}
Since $a_v\cdot p=b_vq$, for any $z\in V$ with $x(z)\in\Delta(v)$, combining~\eqref{eq:minkowski-hyperplane}, \eqref{eq:hyperplane-approx}, and~\eqref{eq:pairing-identity} yields
\begin{equation}\label{eq:contact}
 |Z_{v,i}|\le rh_v^{w_i}\quad(1\le i\le d),\qquad
 |k_v-Z_v\cdot\Psi(z)|=\frac{|a_v\cdot(qx(z)-p)|}{h_v}<\frac{d\rho}{h_v}.
\end{equation}
By Proposition~\ref{prop:return} and the transference inequalities, $\lambda_1(\Lambda^*)\gg1$. For each $v\in\mathcal V_N$ we may choose $z\in V$ with $x(z)\in\Delta(v)$. Since $\Psi$ is bounded, \eqref{eq:contact} gives
\[
 1\ll\|(r^{-1}Z_v,k_v)\|_2\ll r^{-1}\|Z_v\|_2+\rho/H_c.
\]
Since $\rho/H_c\to0$ by~\eqref{eq:Hc}, it follows that $\|Z_v\|_2\gg r$ for every $v\in\mathcal V_N$.

To prove~\eqref{eq:window-margin} it suffices to find $z_*\in V$ with $x(z_*)\notin\bigcup_{v\in\mathcal V_N}\Delta(v)$. Set $\mathcal R_0=\{V\}$. For $j\ge1$, let $\mathcal G_j$ consist of those $I_j\in\mathcal I_j$ that satisfy~\eqref{eq:osc-condition} and whose parent $I_{j-1}$ belongs to $\mathcal R_{j-1}$. Define
\begin{equation}\label{eq:excluded-pairs}
 \mathcal W_j=\bigl\{(v,I_j)\in\mathcal V_N\times\mathcal G_j:
 x(I_j)\cap\Delta(v)\ne\varnothing,\quad F_{h_v}(Z_v,I_j)\le\Theta\bigr\}.
\end{equation}
Retain in $\mathcal R_j$ precisely those $I_j\in\mathcal G_j$ that do not occur in $\mathcal W_j$. Write
\[
 Q_j=q_0R^j,\qquad \delta_j=\frac{\#\mathcal R_j}{\#\mathcal I_j}\qquad(j\ge0).
\]
Thus $\delta_0=1$. We will show that $\delta_j\ge\delta_{j-1}/2$ for every $j\ge1$ by grouping the pairs in $\mathcal W_j$ according to ancestor rectangles.

\begin{lemma}\label{lem:grid-props}
Under the above hypotheses, for all sufficiently small $c>0$ the following hold.
\begin{enumerate}[label=\textup{(\arabic*)},beginpenalty=10000]
\item Every $v\in\mathcal V_N$ satisfies $F_{h_v}(Z_v,V)>\Theta$. For every $I_i\in\mathcal R_i$ ($i\ge0$), $z\in I_i$, $p\in\Z^d$ and integer $N_0\le q\le\min\{N,Q_{i+1}\}$, we have
\begin{equation}\label{eq:extended}
 \|rD_{q/c}(qx(z)-p)\|_\infty\ge\rho.
\end{equation}
\item For $(v,I_j)\in\mathcal W_j$, write $v=(p,q)$, $(h,Z)=(h_v,Z_v)$ and $P_v=q/Q_j=h/R^j$. Then
\begin{equation}\label{eq:firstresolve}
 F_h(Z,I_j)\le\Theta<F_h(Z,I_{j-1}),\qquad 1<P_v\ll_R r^{-1}R^{5j}.
\end{equation}
If $(z^*,\eta^*)$ attains the minimum in~\eqref{eq:F} on $I_j$, then
\begin{equation}\label{eq:gradient}
 |Z_d|\le\min\bigl\{rh^{w_d},\,\Theta/(h\ell_j^\gamma)\bigr\},\qquad
 h\ell_{i,j}|Z_i+Z_d\eta_i^*|\le\Theta\quad(i<d).
\end{equation}
\end{enumerate}
\end{lemma}
\begin{proof}
\textup{(1)} For $v\in\mathcal V_N$, write $(h,Z)=(h_v,Z_v)$. Since all supporting slopes are bounded,
\[
 \|Z\|_2\ll |Z_d|+\max_{i<d}|Z_i+Z_d\eta_i|.
\]
Thus $F_h(Z,V)\gg h\|Z\|_2\gg H_c r\gg1$, whereas $\Theta\to0$ as $r\to0$ for fixed $R$.

Suppose $x(I_i)\cap\Delta(v)\ne\varnothing$ for a retained $I_i$. Then $F_h(Z,I_i)>\Theta$ by the preceding argument if $i=0$ and by the definition of $\mathcal R_i$ if $i\ge1$. If $q\le Q_{i+1}$, then $h/R^i\le R$. For any supporting slope $\eta$ on $I_i$, \eqref{eq:contact} and~\eqref{eq:subdiv-scales} give
\[
 h\ell_{a,i}|Z_a+Z_d\eta_a|\ll r(h/R^i)^{1+w_a}\quad(a<d),\qquad
 h|Z_d|\ell_i^\gamma\ll r(h/R^i)^{1+w_d}.
\]
Hence $F_h(Z,I_i)\ll_R r=o_R(\Theta)$, a contradiction. This proves~\eqref{eq:extended}.

\textup{(2)} The parent $I_{j-1}$ is retained and $x(I_{j-1})$ meets $\Delta(v)$. Thus $F_h(Z,I_{j-1})>\Theta$ and~\eqref{eq:extended} gives $q>Q_j$. The definition of $\mathcal W_j$ and~\eqref{eq:contact} give~\eqref{eq:gradient}. Since $\ell_j^\gamma\ll\ell_{i,j}$ for $i<d$, we obtain
\[
 r\ll\|Z\|_2\ll\frac{\Theta}{h\ell_j^\gamma}
 \ll_R P_v^{-1}R^{(\gamma(1+w_{d-1})-1)j}.
\]
This proves the upper bound in~\eqref{eq:firstresolve} since $\gamma(1+w_{d-1})<6$.
\end{proof}

\subsection{Localization on a common hyperplane}\label{subsec:excluded}
By~\eqref{eq:extended}, Proposition~\ref{prop:buffer} follows if $\delta_j>0$ for every $j$. To count the rectangles occurring in $\mathcal W_j$, we show that the rational points in each of the following groups lie on a common hyperplane.

Fix $j\ge1$. For each $(v,I_j)\in\mathcal W_j$, let $g$ be the unique positive integer such that
\begin{equation}\label{eq:W-group}
 P_v\in
 \begin{cases}
 [1,r^{-4d}), & g=1,\\
 [r^{-4d}R^{16(g-2)},r^{-4d}R^{16(g-1)}), & g\ge2.
 \end{cases}
\end{equation}
The exponents $4d$ and $16$ ensure that $R^{4g}P_v^{-1/4}\le R^8r^d$ for $g\ge2$, as needed in~\eqref{eq:wedge-error}. We have $g\le j$ for small $r$, since $g\ge j+1$ would give $P_v\ge r^{-4d}R^{16(j-1)}$, contradicting~\eqref{eq:firstresolve} uniformly in $j\ge1$.

Subdivide the first range into half-open intervals of ratio $\rho^{-1/2}$ and each subsequent range into intervals of ratio $2$, starting at the left endpoint and truncating the last interval if necessary. Group the pairs by $g$, their common ancestor $I\in\mathcal R_{j-g}$, and the subinterval containing $P_v$. For each $I\in\mathcal R_{j-g}$, this gives at most $\lceil8d/\theta\rceil$ groups if $g=1$ and at most $\lceil16\log R/\log2\rceil$ if $g\ge2$.

Fix a nonempty group $\mathcal W$ with ancestor $I$. For $(v,I_j)\in\mathcal W$, write $(h,Z,k)=(h_v,Z_v,k_v)$. We claim that for every $z_0\in I$ and $\eta\in\partial f(z_0)$,
\begin{equation}\label{eq:ancestor}
 h\left(\max_{i<d}\ell_{i,j-g}|Z_i+Z_d\eta_i|+|k-Z\cdot\Psi(z_0)|\right)
 \ll\Theta R^{4g}P_v^{2\beta}.
\end{equation}
Choose $z\in I_j$ with $x(z)\in\Delta(v)$. For the supremum norm, $\eta=0$ and $Z\cdot(\Psi(z_0)-\Psi(z))=Z'\cdot(z_0-z)$. Since $\ell_{i,j-g}/\ell_{i,j}\le2R^{2g}$, the left-hand side is $O(\Theta R^{2g})$ by~\eqref{eq:gradient} and~\eqref{eq:contact}.

For general $K$, let $(z^*,\eta^*)$ attain the minimum in~\eqref{eq:F} on $I_j$. By~\eqref{eq:gradient} and $w_{d-1}\ge w_d$,
\[
 h|Z_d|\ell_j^\gamma\le\Theta,\qquad
 h|Z_d|\ell_j\ll rh^{1+w_d}R^{-j(1+w_{d-1})}\le rP_v^2.
\]
Using $1+\alpha=(1-\beta)\gamma+\beta$ and $r\le\Theta$, we obtain
\begin{equation}\label{eq:normal-interpolation}
 h|Z_d|\ell_j^{1+\alpha}
 =(h|Z_d|\ell_j^\gamma)^{1-\beta}(h|Z_d|\ell_j)^\beta
 \ll\Theta P_v^{2\beta}.
\end{equation}
Since $z_0,z^*\in I$ and $I$ is retained, \eqref{eq:osc-condition} gives $\|\eta-\eta^*\|_2\le C_*\ell_{j-g}^\alpha$. Thus, by~\eqref{eq:gradient}, \eqref{eq:normal-interpolation}, and $\ell_{j-g}\le2R^{2g}\ell_j$,
\[
 \begin{aligned}
 h\ell_{i,j-g}|Z_i+Z_d\eta_i|
 &\ll \Theta\frac{\ell_{i,j-g}}{\ell_{i,j}}+h|Z_d|\ell_{j-g}^{1+\alpha}\\
 &\ll \Theta R^{2g}+R^{4g}h|Z_d|\ell_j^{1+\alpha}
 \ll \Theta R^{4g}P_v^{2\beta}.
 \end{aligned}
\]
For $\tilde\eta\in\partial f(z)$, concavity gives
\[
 \eta\cdot(z_0-z)\le f(z_0)-f(z)\le\tilde\eta\cdot(z_0-z).
\]
Thus $Z\cdot(\Psi(z_0)-\Psi(z))$ lies between $(Z'+Z_d\eta)\cdot(z_0-z)$ and $(Z'+Z_d\tilde\eta)\cdot(z_0-z)$. Applying the preceding estimate to both slopes and using $|z_{0,i}-z_i|\le2\ell_{i,j-g}$ and~\eqref{eq:contact}, we obtain~\eqref{eq:ancestor}.

Choose $(v_*,I_j^*)\in\mathcal W$ with $|v_*|$ minimal, and put
\[
 q_*=|v_*|,\qquad (a_*,b_*)=(a_{v_*},b_{v_*}),\qquad
 (h_*,Z_*,k_*)=(h_{v_*},Z_{v_*},k_{v_*}).
\]
Let $(v,I_j)\in\mathcal W$ with $v=(p,q)$ and take $z\in I_j$ with $x(z)\in\Delta(v)$. Since $q_*\le q$, \eqref{eq:minkowski-hyperplane} gives
\[
 \|r^{-1}D_{c/q}a_*\|_\infty\le\|r^{-1}D_{c/q_*}a_*\|_\infty\le1,
\]
so $|a_*\cdot(qx(z)-p)|<d\rho$ by~\eqref{eq:hyperplane-approx}.

\begin{lemma}\label{lem:immediate-loc}
Under the hypotheses of Lemma~\ref{lem:grid-props}, for all sufficiently small $c>0$ and every nonempty group $\mathcal W$ with $g=1$, every $(v,I_j)\in\mathcal W$ with $v=(p,q)$ satisfies $a_*\cdot p=b_*q$.
\end{lemma}
\begin{proof}
Fix $(v,I_j)\in\mathcal W$ and choose $z\in I_j$ with $x(z)\in\Delta(v)$. Since $q/q_*<\rho^{-1/2}$ and $q_*/Q_j<r^{-4d}$, applying~\eqref{eq:pairing-identity} and~\eqref{eq:ancestor} to $v_*$ at $z\in I$ gives
\[
 \begin{aligned}
 |a_*\cdot p-b_*q|
 &<d\rho+(q/q_*)h_*|k_*-Z_*\cdot\Psi(z)|\\
 &\ll_R\rho+\rho^{1/2}r^{-8d\beta}=o_R(1)
 \end{aligned}
\]
by~\eqref{eq:theta}. Since $a_*\cdot p-b_*q$ is an integer, it vanishes for all sufficiently small $r$.
\end{proof}

\begin{lemma}\label{lem:delayed-loc}
Under the hypotheses of Lemma~\ref{lem:grid-props}, for all sufficiently small $c>0$ and every nonempty group $\mathcal W$ with $g\ge2$, the primitive vectors $(a_v,b_v)$ of all $(v,I_j)\in\mathcal W$ agree up to sign.
\end{lemma}
\begin{proof}
Fix $z_0\in I$, choose $\eta\in\partial f(z_0)$, and put
\[
 B=R^{j-g},\qquad Q=q_0B=Q_{j-g},\qquad \Lambda'=\Lambda(x(z_0),Q).
\]
We first show that $\lambda_1(\Lambda')\ge k_-r$. Consider a nonzero vector corresponding to $(p,q)$ in~\eqref{eq:scaled-lattice}, with $q\ge0$ by symmetry. For $q\ge Q$ its last coordinate is at least $1$. For $N_0\le q<Q$, the retained ancestor $I$ gives
\[
 \|rD_{Q/c}(qx(z_0)-p)\|_\infty\ge\|rD_{q/c}(qx(z_0)-p)\|_\infty\ge\rho
\]
by~\eqref{eq:extended}, since $Q<Q_j<N$. For $0\le q<N_0$ and $(p,q)\notin\Z v_0$, the horizontal component has supremum norm at least $3\gamma_0/4$ by~\eqref{eq:below-window} and $Q\ge q_0$. For $(p,q)=nv_0$ with $n\in\N$ it equals $nrD_B\Psi(z_0)$, of supremum norm at least $k_-r$. This proves the claim.

For independent $\varphi,\varphi'\in(\Lambda')^*$, put $W=(\Lambda')^*\cap\operatorname{span}_{\R}\{\varphi,\varphi'\}$. This primitive sublattice contains $\Z\varphi+\Z\varphi'$ with finite index. Since $\Lambda'$ is unimodular, \eqref{eq:orthcovol} and Minkowski's second theorem applied to the rank-$(d-1)$ lattice $\Lambda'\cap W^\perp$ give
\begin{equation}\label{eq:wedge-lower}
 \|\varphi\wedge\varphi'\|_2
 \ge\covol W=\covol(\Lambda'\cap W^\perp)
 \gg\lambda_1(\Lambda')^{d-1}\gg r^{d-1}.
\end{equation}

For each $(v,I_j)\in\mathcal W$, write $(h,Z,k)=(h_v,Z_v,k_v)$. By~\eqref{eq:scaled-dual} and~\eqref{eq:pairing-identity}, the image of $(a_v,b_v)$ in $(\Lambda')^*$ is
\[
 \varphi_v=\bigl(r^{-1}D_B^{-1}Z,\,B(k-Z\cdot\Psi(z_0))\bigr).
\]
Writing $Z=Z_d(-\eta,1)+(Z'+Z_d\eta,0)$, we obtain
\[
 \varphi_v=Z_d\varphi_0+e_v,\qquad
 \varphi_0=\bigl(r^{-1}D_B^{-1}(-\eta,1),\,0\bigr),
\]
where
\[
 e_v=\bigl(r^{-1}D_B^{-1}(Z'+Z_d\eta,0),\,B(k-Z\cdot\Psi(z_0))\bigr).
\]
Since $|Z_d|\le rh^{w_d}$, $h/B=P_vR^g$, and $w_d\le1/2$, we have
\[
 |Z_d|\|\varphi_0\|_2\ll (h/B)^{w_d}\le(P_vR^g)^{1/2}.
\]
For $i<d$ we have $B^{-w_i}\asymp B\ell_{i,j-g}$. Thus, by~\eqref{eq:ancestor},
\begin{align*}
 \|e_v\|_2
 &\ll \frac{B}{r}\left(\max_{i<d}\ell_{i,j-g}|Z_i+Z_d\eta_i|
                 +|k-Z\cdot\Psi(z_0)|\right)\\
 &\ll\frac{B}{rh}\Theta R^{4g}P_v^{2\beta}
 \ll_R\frac{\rho}{r}R^{3g}P_v^{-1+2\beta}.
\end{align*}
Since $2\beta<1/4$, the lower endpoint in~\eqref{eq:W-group} gives
\begin{equation}\label{eq:wedge-error}
 (P_vR^g)^{1/2}\|e_v\|_2
 \ll_R\frac{\rho}{r}R^{4g}P_v^{-1/4}
 \le\frac{\rho}{r}R^{4g}r^dR^{-4(g-2)}
 \ll_R \rho r^{d-1}.
\end{equation}
For $(v,I_j),(v',I'_j)\in\mathcal W$ we have $1/2<P_v/P_{v'}<2$. Since $P_vR^g\ge1$, it follows from~\eqref{eq:wedge-error} that
\begin{align*}
 \|\varphi_v\wedge\varphi_{v'}\|_2
 &\le |Z_{v,d}|\|\varphi_0\|_2\|e_{v'}\|_2
     +|Z_{v',d}|\|\varphi_0\|_2\|e_v\|_2+\|e_v\|_2\|e_{v'}\|_2\\
 &\ll_R \rho r^{d-1}+(\rho r^{d-1})^2=o_R(r^{d-1}).
\end{align*}
Thus $\varphi_v$ and $\varphi_{v'}$ are linearly dependent by~\eqref{eq:wedge-lower}. Since the dual transformation is invertible and $(a_v,b_v)$ and $(a_{v'},b_{v'})$ are primitive, they coincide up to sign.
\end{proof}

\subsection{Counting excluded rectangles}\label{subsec:counting}
\begin{proof}[Proof of Proposition~\ref{prop:buffer}]
With the choices of Section~\ref{subsec:buffer}, we estimate the loss $\delta_{j-1}-\delta_j$ for each $j\ge1$.

Fix a nonempty group $\mathcal W$ as in~\eqref{eq:W-group} with ancestor $I\in\mathcal R_{j-g}$ at level $j-g$. By Lemma~\ref{lem:immediate-loc} if $g=1$ and Lemma~\ref{lem:delayed-loc} if $g\ge2$, every $(v,I_j)\in\mathcal W$ with $v=(p,q)$ satisfies $a_*\cdot p=b_*q$. For each such pair, choose $z\in I_j$ with $x(z)\in\Delta(v)$. Since $|a_*\cdot(qx(z)-p)|<d\rho$ and $q_*\le q$, \eqref{eq:pairing-identity} gives
\[
 |k_*-Z_*\cdot\Psi(z)|=\frac{|a_*\cdot(qx(z)-p)|}{h_v}<\frac{d\rho}{h_v}\le\frac{d\rho}{h_*}.
\]
Consequently, every rectangle $I_j$ occurring in $\mathcal W$ meets the set
\[
 E=\{z\in I:|k_*-Z_*\cdot\Psi(z)|\le d\rho/h_*\}.
\]
We apply Lemma~\ref{lem:rel-boundary} to $(G,b)=(Z_*\cdot\Psi,k_*)$ if $Z_{*,d}\ge0$ and to $(G,b)=(-Z_*\cdot\Psi,-k_*)$ otherwise. In either case $G$ is concave and $E=\{z\in I:|G(z)-b|\le d\rho/h_*\}$. Recall also that $H_c\le h_v\le N/q_0$, $(r^{-1}Z_v,k_v)\in\Lambda^*_{\mathrm{prim}}$, and $|Z_{v,i}|\le rh_v^{w_i}$ for $1\le i\le d$, so~\eqref{eq:strip} applies.

If $g=1$, then~\eqref{eq:firstresolve} gives $F_{h_*}(Z_*,I)>\Theta$. Since $E\subset E_{h_*}(Z_*,k_*,I)$ by~\eqref{eq:Eh}, \eqref{eq:strip} gives
\[
 \vol_{d-1}(E)<R^{-1}\vol_{d-1}(I).
\]
Since $\ell_{i,j}/\ell_{i,j-1}\le2R^{-1-w_{d-1}}\le1/2$ for $1\le i<d$, Lemma~\ref{lem:rel-boundary} bounds the fraction of level-$j$ rectangles in $I$ meeting $E$ by $O(R^{-1}+R^{-1-w_{d-1}})=O(R^{-1})$.

If $g\ge2$, Lemma~\ref{lem:delayed-loc} gives $(Z_v,k_v)=\pm(Z_*,k_*)$ for each $(v,I_j)\in\mathcal W$. Since $|v|<2q_*$, we have $d\rho/h_*<2d\rho/h_v$. Thus, if the parent $I_{j-1}$ of $I_j$ were contained in $E$, we would have
\[
 I_{j-1}=E_{h_v}(Z_v,k_v,I_{j-1}),
\]
contrary to~\eqref{eq:strip} and~\eqref{eq:firstresolve}. Thus $I_{j-1}$ meets both $E$ and its complement, and hence meets $\partial E$. As $\ell_{i,j-1}/\ell_{i,j-g}\le2R^{-(1+w_{d-1})(g-1)}<1/2$ for $1\le i<d$, Lemma~\ref{lem:rel-boundary} bounds the proportion of level-$(j-1)$ rectangles in $I$ meeting $\partial E$ by $O(R^{-(1+w_{d-1})(g-1)})$. This also bounds the fraction of level-$j$ rectangles in $I$ that occur in $\mathcal W$.

Every level-$(j-g)$ rectangle contains the same number of level-$j$ rectangles. As noted after~\eqref{eq:W-group}, for each $I\in\mathcal R_{j-g}$ there are $O(1)$ nonempty groups for $g=1$ and $O(\log R)$ for each $2\le g\le j$. The fraction of level-$j$ rectangles whose parent lies in $\mathcal R_{j-1}$ is $\delta_{j-1}$. Summing over the groups and using~\eqref{eq:geomcount} gives
\[
 \delta_{j-1}-\delta_j\ll R^{-1}\delta_{j-1}
 +(\log R)\sum_{g=2}^j R^{-(1+w_{d-1})(g-1)}\delta_{j-g}+R^{-j(1-\alpha)(1+w_{d-1})}.
\]
The last term bounds the fraction of rectangles failing~\eqref{eq:osc-condition} and is absent for the supremum norm. The implied constant is independent of $R$ and $\sigma$.

Suppose $\delta_i\ge \delta_{i-1}/2$ for $1\le i<j$. Then $\delta_{j-1}\ge2^{-(j-1)}$ and $\delta_{j-g}\le2^{g-1}\delta_{j-1}$ for $2\le g\le j$. Dividing by $\delta_{j-1}$ gives
\begin{align*}
 \frac{\delta_{j-1}-\delta_j}{\delta_{j-1}}&\ll R^{-1}+(\log R)\sum_{g=2}^j(2R^{-1-w_{d-1}})^{g-1}+2^{j-1}R^{-j(1-\alpha)(1+w_{d-1})}\\
 &\ll R^{-1}+(\log R)R^{-1-w_{d-1}}+R^{-(1-\alpha)(1+w_{d-1})}.
\end{align*}
The last bound uses $R\ge4$ and $2R^{-(1-\alpha)(1+w_{d-1})}\le1$. Its implied constant depends only on $\wt$ and $\|\cdot\|$. Fix $R=R(\wt,\|\cdot\|)\ge R_1$ sufficiently large that this bound is less than $1/2$. With this $R$, the induction yields $\delta_j\ge \delta_{j-1}/2>0$ for all $j\ge1$ and all sufficiently small $c>0$ (with threshold independent of $N$, $v_0$, and $\sigma$).

Finally, choose $j$ with $Q_{j+1}\ge N$ and take any $I_j\in\mathcal R_j$. By~\eqref{eq:extended}, every $z_*\in I_j$ satisfies~\eqref{eq:window-margin}.
\end{proof}

\subsection{Returning to an admissible rectangle}\label{subsec:final-return}
\begin{proof}[Proof of Proposition~\ref{prop:prescription}]
Fix $\gamma,\theta,R$ as in Proposition~\ref{prop:buffer}, so that $0<\theta<w_d/(1+w_1)$, and recall $\rho=r^\theta$. Set $\sigma=1+\varepsilon/2$ and
\[
 \tau=(\rho/2)^{1/(1+w_d)},\qquad H=r^{-1/w_d}\varepsilon^{-1/(1+w_d)}.
\]
Since $w_d\le1/2$ and $\theta<1$, we have
\[
 r\tau H\ge 2^{-1/(1+w_d)}r^{1+\theta/(1+w_d)-1/w_d}\longrightarrow\infty
 \qquad\text{as }r\downarrow0.
\]
Thus~\eqref{eq:Hc} gives $\tau H>H_c+2$ for all sufficiently small $r$, uniformly in $0<\varepsilon\le1/2$.

Set $D=w_d^{-1}+2/(d-1)$. Since $1-w_1\ge(d-1)w_d$, we have $Dw_d>1$ and $D(1-w_1)\ge1+2w_d$. Apply Proposition~\ref{prop:prep} with parameters $\gamma,\theta,R,D,\sigma,\tau H$ to $\Lambda(\widehat v,|v|)\in\K$. By Lemma~\ref{lem:iteration}\textup{(3)}, we obtain $v_0=(p_0,q_0)\in\Q_c$ such that $B(v_0)\subset B(v)$, the inequality $\|D_{q/c}(qx-p)\|_\infty>k_+$ holds on $B(v_0)$ for all $p\in\Z^d$ and integers $\lambda_c|v|<q\le\lambda_c q_0$, and~\eqref{eq:strip} holds for $\Lambda(\widehat v_0,q_0)$ for $1\le h\le\tau H$. With $n=\lceil D\log(\tau H)/\log(2A)\rceil\ge1$,
\begin{equation}\label{eq:intermediate-growth}
 1<A^n\le\frac{q_0}{|v|}\le(2A)^n\le2A(\tau H)^D.
\end{equation}

Set $Q=Hq_0$ and $N=\lfloor\tau Q\rfloor$. Since $q_0\ge1$ and $\tau H>H_c+2$, we have $N_0=\lceil H_cq_0\rceil\le N\le\tau Hq_0$. Proposition~\ref{prop:buffer} therefore gives $z_*\in V$ such that $x_*=x(z_*)$ satisfies~\eqref{eq:window-margin}.

For $x\in B(x_*,Q)$, write $x=x_*+(rQ)^{-1}D_{c/Q}W$ with $W\in U$, and put
\[
 X=rD_{q_0/c}(q_0x-p_0)=r\Psi(z_*)+H^{-1}D_H^{-1}W.
\] With $b$ as in Lemma~\ref{lem:shell}, for sufficiently small $r$ (uniformly in $\varepsilon$),
\[
 \|X-r\Psi(z_*)\|_2\le\frac{\sqrt d}{2}H^{-1-w_d}=\frac{\sqrt d}{2}r^{1+1/w_d}\varepsilon<br\varepsilon.
\]
Hence $\|X\|_\infty\le2k_+r<1/2$ for small $r$, so $B(x_*,Q)\subset B(v_0)$ and~\eqref{eq:below-window} holds throughout $B(x_*,Q)$. Since $r^{-1}X\in B_2(\Psi(z_*),b\varepsilon)$, Lemma~\ref{lem:shell} gives
\[
 \begin{aligned}
 \|D_{q_0/t}(q_0x-p_0)\|&>1 &&\text{for }0<t\le c,\\
 \|D_{q_0/t}(q_0x-p_0)\|&<1 &&\text{for }t\ge(1+\varepsilon)c.
 \end{aligned}
\]
In particular, $\|X\|>r$ and hence $\|X\|_\infty>k_-r$. By~\eqref{eq:A-level} and continuity,
\[
 c<q_0\mathcal A(x,v_0)<(1+\varepsilon)c.
\]
For $u=(p,q)\ne v_0$ with $1\le q\le q_0$, we have $(p,q)\notin\Z v_0$ and $q<N_0$ for small $r$, so~\eqref{eq:below-window} gives
\[
 \|D_{q_0/((1+\varepsilon)c)}(qx-p)\|_\infty
 >\frac{3\gamma_0}{4r(3/2)^{w_1}}>k_+.
\]
Hence by~\eqref{eq:threshold},
\[
 \mathcal A(x,u)>\frac{(1+\varepsilon)c}{q_0}>\mathcal A(x,v_0).
\]
Thus $v_0$ is a best approximation throughout $B(x_*,Q)$.

We next show that every $x\in B(x_*,Q)$ satisfies
\begin{equation}\label{eq:return-gap}
 \lambda_1^\infty(\Lambda(x,Q))\ge\tau,\qquad
 q\mathcal A(x,(p,q))>c\quad
 (p\in\Z^d,\ \lambda_c q_0<q\le N).
\end{equation}
By~\eqref{eq:threshold}, the second inequality holds whenever $\|rD_{q/c}(qx-p)\|_\infty>k_+r$. Consider any nonzero vector $(rD_{Q/c}(qx-p),q/Q)\in\Lambda(x,Q)$ with $q\ge0$. If $q>N$, then $q>\tau Q$, so $q/Q>\tau$. If $0\le q<N_0$ and $(p,q)\notin\Z v_0$, then~\eqref{eq:below-window} gives
\[
 \|rD_{Q/c}(qx-p)\|_\infty\ge H^{w_d}\|rD_{q_0/c}(qx-p)\|_\infty>\frac{3\gamma_0}{4}>\tau,
\]
and when $\lambda_c q_0<q<N_0$, we also have
\begin{align*}
 \|rD_{q/c}(qx-p)\|_\infty
 &\ge\min\{(q/q_0)^{w_1},1\}\|rD_{q_0/c}(qx-p)\|_\infty\\
 &>\frac{3\gamma_0}{4}\lambda_c^{w_1}=\frac32 k_+r>k_+r.
\end{align*}
If $0\le q<N_0$ and $(p,q)\in\Z v_0$, then $(p,q)=jv_0$ for some $j\in\N$ since $(p,q)\ne0$. Thus
\begin{gather*}
 \|rD_{Q/c}(qx-p)\|_\infty=j\|D_HX\|_\infty\ge H^{w_d}\|X\|_\infty>k_-rH^{w_d}\ge k_->\tau,\\
 q\mathcal A(x,(p,q))=jq_0\mathcal A(x,jv_0)\ge jq_0\mathcal A(x,v_0)>c.
\end{gather*}
Finally, if $N_0\le q\le N$, then
\[
 \|rD_{q/c}q(x-x_*)\|_\infty=\|(q/Q)D_{q/Q}W\|_\infty\le\frac12(q/Q)^{1+w_d}\le\frac12\tau^{1+w_d}=\frac\rho4,
\]
so~\eqref{eq:window-margin} gives $\|rD_{q/c}(qx-p)\|_\infty\ge\frac34\rho>k_+r$ for small $r$. Hence
\[
 \|rD_{Q/c}(qx-p)\|_\infty\ge(Q/q)^{w_d}\frac34\rho
 \ge\tau^{-w_d}\frac34\rho=\frac32\tau.
\]
This proves~\eqref{eq:return-gap}. In particular, $\lambda_1(\Lambda(x_*,Q))\ge\lambda_1^\infty(\Lambda(x_*,Q))\ge\tau$.

Applying Proposition~\ref{prop:return} to $\Lambda(x_*,Q)$ at scale $C_0\tau^{-1/w_d}$ and using~\eqref{eq:primitive-coords}, \eqref{eq:rectangle-transfer}, and~\eqref{eq:admissible}, we obtain a primitive integer vector $v'=(p',q')$ such that
\[
 B(v')\subset B(x_*,Q),\qquad v'\in\Q_c,\qquad
 q_0<Q<q'\le2C_0\tau^{-1/w_d}Q.
\]
By~\eqref{eq:lambda-c} and the definitions of $\rho$ and $\tau$,
\[
 \frac{\lambda_c q'}{\tau Q}
 \le 2C_0\lambda_c\tau^{-1-1/w_d}
 \asymp r^{1/w_1-\theta/w_d}\longrightarrow0\qquad\text{as }r\downarrow0,
\]
since $\theta<w_d/(1+w_1)$ implies $\theta/w_d<1/w_1$. Thus, for small $c$, $\lambda_c q'\le\tau Q/2\le N$ since $\tau Q>2$. By~\eqref{eq:return-gap}, every $x\in B(v')$ satisfies $q\mathcal A(x,(p,q))>c$ for $\lambda_c q_0<q\le\lambda_c q'$. Since $B(v')\subset B(v_0)$, \eqref{eq:threshold} gives the same inequality for $\lambda_c|v|<q\le\lambda_c q_0$. Finally, by~\eqref{eq:intermediate-growth},
\[
 \frac{q'}{|v|}\le4AC_0\tau^{D-1/w_d}H^{D+1}\ll_c\varepsilon^{-\chi}
\]
with $\chi=(D+1)/(1+w_d)$. All smallness conditions on $c$ are independent of $\varepsilon$ and $v$.
\end{proof}

\section{Hausdorff dimension of the level sets}\label{sec:dimension}
Fix $c>0$ sufficiently small that Lemma~\ref{lem:free}, \eqref{eq:branch-exponent}, and Proposition~\ref{prop:prescription} apply, and that $d-\varepsilon_A/(1+w_d)>0$. Choose $v_0\in\Q_c$ and set $\mathcal B_0=\{B(v_0)\}$.

At each level $\ell\ge1$, apply Lemma~\ref{lem:free} to every $B(v)\in\mathcal B_{\ell-1}$ to obtain $N_A$ disjoint subrectangles $B(v_1)$ with $A|v|\le|v_1|\le2A|v|$. If $\ell=2^i$ for some integer $i\ge1$, apply Proposition~\ref{prop:prescription} with $\varepsilon=2^{-i}$ to each $v_1$ and replace $B(v_1)$ by one subrectangle $B(v')\subset B(v_1)$. Then $|v'|\le C_c2^{i\chi}|v_1|$, where $\chi$ is as in Proposition~\ref{prop:prescription} and $C_c\ge1$ is independent of $i$ and $v_1$. The prescribed best approximation $u_i=(p_i,q_i)$ satisfies $|v_1|<q_i<|v'|$ and
\[
 \|D_{q_i/t}(q_ix-p_i)\|<1\qquad\text{for all }x\in B(v')\text{ and }t\ge(1+2^{-i})c.
\]
At all other levels set $v'=v_1$, and let $\mathcal B_\ell$ be the family of all resulting rectangles $B(v')$ as $B(v)$ ranges over $\mathcal B_{\ell-1}$. Then $\mathcal B_\ell$ consists of $N_A^\ell$ pairwise disjoint closed rectangles with $v'\in\Q_c$; each rectangle $B(v)\in\mathcal B_{\ell-1}$ contains $N_A$ rectangles $B(v')\in\mathcal B_\ell$, and by Lemma~\ref{lem:free}, \eqref{eq:threshold}, and Proposition~\ref{prop:prescription} every $x\in B(v')$ satisfies $q\mathcal A(x,(p,q))>c$ for all $p\in\Z^d$ and integers $\lambda_c|v|<q\le\lambda_c|v'|$. Since $|v'|\ge |v_0|A^\ell$ for every $B(v')\in\mathcal B_\ell$, their diameters tend to zero uniformly. Define the nonempty compact set
\[
 F_c=\bigcap_{\ell\ge0}\bigcup_{B\in\mathcal B_\ell}B.
\]

\begin{proposition}\label{prop:cantor}
For every sufficiently small $c>0$, the compact set $F_c$ constructed above satisfies
\[
 F_c\subset\{x\in\R^d:\mu(x)=c\}\setminus\operatorname{DI}(b_1c^{1-1/(dw_1)})
\]
and
\[
 \dimH F_c\ge d-\frac{\varepsilon_A}{1+w_d},
\]
where $b_1=b_1(\wt,\|\cdot\|)>0$.
\end{proposition}
\begin{proof}
Fix $x\in F_c$, and let $B(v_\ell)\in\mathcal B_\ell$ ($\ell\ge0$) be the nested sequence of rectangles containing $x$. Since $|v_\ell|\to\infty$, the intervals $(\lambda_c|v_{\ell-1}|,\lambda_c|v_\ell|]$ ($\ell\ge1$) partition $(\lambda_c|v_0|,\infty)$, so every integer $q>\lambda_c|v_0|$ and every $p\in\Z^d$ satisfy
\[
 q\mathcal A(x,(p,q))>c.
\]
By~\eqref{eq:A-level}, $\|D_{q/t}(qx-p)\|>1$ for every $0<t\le c$, so $\mu(x)\ge c$. Conversely, fix $t>c$ and let $u_i=(p_i,q_i)$ be the best approximation prescribed at level $2^i$. For all sufficiently large $i$ we have $(1+2^{-i})c\le t$, so Proposition~\ref{prop:prescription} gives
\[
 \|D_{q_i/t}(q_ix-p_i)\|<1.
\]
Since $q_i\to\infty$, we have $\mu(x)\le t$. Letting $t\downarrow c$ gives $\mu(x)=c$.

Set
\[
 b_1=\gamma_0\bigl(\gamma_0/(2k_+)\bigr)^{1/w_1},\qquad
 \varepsilon_c=b_1c^{1-1/(dw_1)},\qquad T_\ell=\gamma_0|v_\ell|.
\]
By~\eqref{eq:lambda-c}, $\varepsilon_c=\gamma_0 c/\lambda_c$ and hence $T_\ell/\varepsilon_c=\lambda_c|v_\ell|/c$. Since $\lambda_c<1$, the comparison of norms in Section~\ref{subsec:free-returns} and~\eqref{eq:rect-short-height} give, for every $\ell\ge0$, $p\in\Z^d$, and integer $1\le q<T_\ell$,
\[
 \|D_{T_\ell/\varepsilon_c}(qx-p)\|
 \ge\frac{\lambda_c^{w_1}}{k_+r}\|rD_{|v_\ell|/c}(qx-p)\|_\infty
 \ge \frac{\gamma_0\lambda_c^{w_1}}{k_+r}=2.
\]
Since $T_\ell\to\infty$ as $\ell\to\infty$, we have $x\notin\operatorname{DI}(\varepsilon_c)$, proving the inclusion and~\eqref{eq:Fc-DI}.

Dividing the mass of each rectangle equally among its $N_A$ children defines a Borel probability measure $\nu$ supported on $F_c$ with $\nu(B)=N_A^{-\ell}$ for $B\in\mathcal B_\ell$.

For $\ell\ge1$ and $B(v)\in\mathcal B_\ell$, we have
\begin{align*}
 \log|v|&\le\log|v_0|+\ell\log(2A)+\sum_{1\le i\le\log_2\ell}(\log C_c+i\chi\log2)\\
 &=\ell\log(2A)+O_c\bigl((\log(\ell+2))^2\bigr).
\end{align*}
The error is $o(\ell)$ as $\ell\to\infty$ with $c$ fixed, uniformly in $B(v)\in\mathcal B_\ell$.

Recall that $r=c^{1/d}$ and set
\[
 R_\ell=r^{-1}c^{w_d}(2A)^{-\ell(1+w_d)}.
\]
Suppose $B(v)\in\mathcal B_\ell$ ($\ell\ge1$) meets $B_2(y,R_\ell)$ at $z$, and set $Q=\max\{|v|,(2A)^\ell\}$. Since $Q\ge|v|$, it follows from~\eqref{eq:rectangles} that some translate of $B(0,Q)$ lies in $B(v)$ and contains $z$. Its longest side has length $r^{-1}c^{w_d}Q^{-1-w_d}\le R_\ell$. Thus the translate lies in $z+[-R_\ell,R_\ell]^d\subset y+[-2R_\ell,2R_\ell]^d$, and
\[
 \vol_d\bigl(B(v)\cap(y+[-2R_\ell,2R_\ell]^d)\bigr)
 \ge Q^{-(d+1)}\ge (2A)^{-\ell(d+1)}e^{-o(\ell)}.
\]
The rectangles in $\mathcal B_\ell$ are disjoint, so the sum of these volumes is at most $(4R_\ell)^d$. Since each rectangle has mass $N_A^{-\ell}$, we obtain from~\eqref{eq:branch-exponent} and the definition of $R_\ell$
\[
 \nu\bigl(B_2(y,R_\ell)\bigr)
 \le (4R_\ell)^d(2A)^{\ell(d+1)}N_A^{-\ell}e^{o(\ell)}
 \ll_c R_\ell^{\,s}e^{o(\ell)},
\]
where $s=d-\varepsilon_A/(1+w_d)>0$ and the error is uniform in $y$. Fix $0<s'<s$. Since $R_{\ell+1}/R_\ell=(2A)^{-(1+w_d)}<1$, we have $R_\ell^{s-s'}e^{o(\ell)}\to0$ as $\ell\to\infty$. For every sufficiently small $r_*>0$, choosing $\ell\ge1$ with $R_{\ell+1}<r_*\le R_\ell$ gives
\[
 \nu\bigl(B_2(y,r_*)\bigr)\le\nu\bigl(B_2(y,R_\ell)\bigr)
 \ll_{c,s'}R_\ell^{s'}\ll_{c,s'}r_*^{s'},
\]
uniformly in $y\in\R^d$. By the mass distribution principle, $\dimH F_c\ge s'$. Letting $s'\uparrow s$ gives
\[
 \dimH F_c\ge d-\frac{\varepsilon_A}{1+w_d}.\qedhere
\]
\end{proof}

\begin{proof}[Proof of Theorem~\ref{thm:dimension}]
As $c\downarrow0$, \eqref{eq:lambda-c} and~\eqref{eq:A-NA} give
\[
 \log(2A)=\frac{\log(1/c)}{dw_1}+O_{\wt,\|\cdot\|}(1),\qquad 
 \log N_A=(d+1)\log A+\log b_0+o(1).
\]
Substituting these estimates into~\eqref{eq:branch-exponent} and Proposition~\ref{prop:cantor} yields
\[
 \dimH F_c\ge d-\frac{dw_1}{(1+w_d)\log(1/c)}\Bigl(\log\frac{2^{d+1}}{b_0}+o(1)\Bigr).
\]
Since $F_c\subset\{x\in\R^d:\mu(x)=c\}$ and $b_0$ depends only on $d$, this gives~\eqref{eq:main} with $C=C(\wt)$ for all $0<c<c_0(\wt,\|\cdot\|)$. The dimension limit follows by letting $c\downarrow0$.
\end{proof}

\begin{proof}[Proof of Theorem~\ref{thm:hall}]
With $c_0$ and $C$ as in Theorem~\ref{thm:dimension}, choose $c_*\in(0,c_0)$ such that $d-C/\log(1/c_*)>0$, and set $t_0=c_*^{-1}$. For every $0<c\le c_*$, Theorem~\ref{thm:dimension} gives $\dimH\{x\in\R^d:\mu(x)=c\}>0$, so there exists $x\in\R^d$ with $\mu(x)=c>0$. Since $\mu$ vanishes on $\mathbb Q^d$, we have $x\in\R^d\setminus\mathbb Q^d$ and hence $c^{-1}\in\mathcal L$. Therefore $[t_0,\infty)\subset\mathcal L$.
\end{proof}

\subsection*{Acknowledgments}
We thank Nikolay Moshchevitin for bringing this problem to our attention and Zhijing Wendy Wang for her helpful suggestions. We are grateful to Yitwah Cheung for reading an earlier draft and pointing out that our method applies to arbitrary norms.

\subsection*{Declaration of AI use}
We used generative AI tools to help develop and check the proofs and to improve the exposition. We have verified all mathematical arguments and take full responsibility for the contents of this paper.

\appendix
\section{Estimates for general convex bodies}\label{app:geometry}
We estimate the proportion of rectangles failing~\eqref{eq:osc-condition} and prove the volume bound~\eqref{eq:Z-volume}.

\subsection{Variation of supporting slopes}\label{app:oscillation}
For a closed cube $I$ and $a>0$, write $aI$ for its concentric dilation by the factor $a$.

\begin{lemma}\label{lem:hessian}
Let $\nu_f=\Delta(-f)$ be the distributional Laplacian measure of $-f$ on $(-k_-/4,k_-/4)^{d-1}$. For every closed cube $I\subset\R^{d-1}$ of half-width $\ell>0$ with $3I\subset(-k_-/4,k_-/4)^{d-1}$,
\[
 \diam\Bigl(\bigcup_{z_0\in I}\partial f(z_0)\Bigr)\ll_d\ell^{2-d}\nu_f(3I).
\]
Moreover, $\nu_f([-k_-/8,k_-/8]^{d-1})\ll1$ uniformly in $1\le\sigma\le3/2$.
\end{lemma}
\begin{proof}
Fix $0<\varepsilon<\ell/2$ and a nonnegative radial mollifier $\psi_\varepsilon\in C_c^\infty(B_2(0,\varepsilon))$ with $\int\psi_\varepsilon=1$. On $2I$, set $f_\varepsilon=f*\psi_\varepsilon$ and $\bar\eta_\varepsilon=\vol_{d-1}(2I)^{-1}\int_{2I}\nabla f_\varepsilon(z)\,dz$. For $z,w\in2I$, we have $\|z-w\|_2\le4\sqrt{d-1}\,\ell$ and
\[
 \nabla f_\varepsilon(z)-\nabla f_\varepsilon(w)=\int_0^1 D^2f_\varepsilon((1-t)w+tz)(z-w)\,dt.
\]
Since $-D^2f_\varepsilon(u)$ is symmetric positive semidefinite,
\[
 \|D^2f_\varepsilon(u)\|_{\mathrm{op}}\le\operatorname{tr}\bigl(-D^2f_\varepsilon(u)\bigr)=-\Delta f_\varepsilon(u).
\]
Splitting $[0,1]$ at $1/2$, exchanging $(z,w)$ on $[1/2,1]$, and substituting $u=(1-t)w+tz\in2I$ for $t\in[0,1/2]$ (so that $dw=(1-t)^{1-d}\,du\le2^{d-1}\,du$), we obtain from $2I+B_2(0,\varepsilon)\subset3I$ and Fubini's theorem
\begin{align*}
 \int_{2I}\|\nabla f_\varepsilon(z)-\bar\eta_\varepsilon\|_2\,dz
 &\le\frac{8\sqrt{d-1}\,\ell}{\vol_{d-1}(2I)}\int_{2I}\int_{2I}\int_0^{1/2}\|D^2f_\varepsilon((1-t)w+tz)\|_{\mathrm{op}}\,dt\,dw\,dz\\
 &\le2^{d+1}\sqrt{d-1}\,\ell\int_{2I}\bigl(-\Delta f_\varepsilon(u)\bigr)\,du
 =2^{d+1}\sqrt{d-1}\,\ell\int(\mathbf 1_{2I}*\psi_\varepsilon)\,d\nu_f\\
 &\le2^{d+1}\sqrt{d-1}\,\ell\,\nu_f(3I).
\end{align*}
Since $\|\nabla f(z)\|_2\le L_K$ almost everywhere, $\nabla f_\varepsilon\to\nabla f$ in $L^1(2I;\R^{d-1})$ as $\varepsilon\downarrow0$. Letting $\varepsilon\downarrow0$ with $\bar\eta_I=\vol_{d-1}(2I)^{-1}\int_{2I}\nabla f(z)\,dz$ yields
\[
 \int_{2I}\|\nabla f(z)-\bar\eta_I\|_2\,dz\ll_d\ell\,\nu_f(3I).
\]

Fix $z_0\in I$ and $\eta\in\partial f(z_0)$ with $\eta\ne\bar\eta_I$, and put $e=(\bar\eta_I-\eta)/\|\bar\eta_I-\eta\|_2$. The sector
\[
 S=\bigl\{z\in B_2(z_0,\ell)\setminus\{z_0\}:e\cdot(z-z_0)\ge\tfrac12\|z-z_0\|_2\bigr\}
\]
lies in $2I$ and satisfies $\vol_{d-1}(S)\asymp_d\ell^{d-1}$ for every $d\ge2$. At almost every $z\in S$, $f$ is differentiable and adding the supporting inequalities at $z_0$ and $z$ gives $(\eta-\nabla f(z))\cdot(z-z_0)\ge0$, so
\[
 \|\nabla f(z)-\bar\eta_I\|_2\|z-z_0\|_2
 \ge\bigl(\bar\eta_I-\nabla f(z)\bigr)\cdot(z-z_0)
 \ge(\bar\eta_I-\eta)\cdot(z-z_0)
 \ge\tfrac12\|\eta-\bar\eta_I\|_2\|z-z_0\|_2.
\]
Integrating $\|\nabla f(z)-\bar\eta_I\|_2\ge\tfrac12\|\eta-\bar\eta_I\|_2$ over $S\subset2I$ gives
\[
 \|\eta-\bar\eta_I\|_2\ll_d\ell^{2-d}\nu_f(3I),
\]
which holds trivially when $\eta=\bar\eta_I$. The triangle inequality yields the diameter estimate.

To bound $\nu_f([-k_-/8,k_-/8]^{d-1})$, fix a smooth cutoff $\chi_0\in C_c^\infty((-k_-/4,k_-/4)^{d-1})$ with $\chi_0\ge0$ and $\chi_0\equiv1$ on $[-k_-/8,k_-/8]^{d-1}$. Since $\nu_f\ge0$ and $\|\nabla f(z)\|_2\le L_K$ almost everywhere, integration by parts gives, uniformly in $\sigma$,
\[
 \nu_f([-k_-/8,k_-/8]^{d-1})\le\int\chi_0\,d\nu_f=\int\nabla f(z)\cdot\nabla\chi_0(z)\,dz\le L_K\|\nabla\chi_0\|_{L^1}\ll1.\qedhere
\]
\end{proof}

Let $0<\alpha<1$ and let $C_*$ be as in~\eqref{eq:osc-condition}. For the subdivisions of~\eqref{eq:subdiv-scales}, we claim that
\begin{equation}\label{eq:geomcount}
 \frac{\#\{I\in\mathcal I_j:\diam(\bigcup_{z\in I}\partial f(z))>C_*\ell_j^\alpha\}}{\#\mathcal I_j}
 \ll\ell_j^{1-\alpha}\ll R^{-j(1-\alpha)(1+w_{d-1})},
\end{equation}
uniformly in $j\ge0$, $R\ge4$ and $1\le\sigma\le3/2$.

For $I\in\mathcal I_j$, let $\widetilde I$ be the concentric cube of half-width $\ell_j$. Since $\ell_j\le\delta_V\le\delta_*$, \eqref{eq:V-cube} implies that every $3\widetilde I$ lies in $[-k_-/8,k_-/8]^{d-1}$. The centers are spaced by $2\ell_{i,j}$ in coordinate $i$, so the cubes $3\widetilde I$ have multiplicity $O_d(\ell_j^{d-1}/\prod_{i<d}\ell_{i,j})$. Lemma~\ref{lem:hessian} therefore gives
\[
 \sum_{I\in\mathcal I_j}\diam\Bigl(\bigcup_{z\in I}\partial f(z)\Bigr)
 \ll\ell_j^{2-d}\sum_{I\in\mathcal I_j}\nu_f(3\widetilde I)
 \ll\frac{\ell_j}{\prod_{i<d}\ell_{i,j}}.
\]
Each rectangle failing~\eqref{eq:osc-condition} contributes more than $C_*\ell_j^\alpha$ to the sum. Dividing by $C_*\ell_j^\alpha\#\mathcal I_j$ and using $\#\mathcal I_j=\delta_V^{d-1}/\prod_{i<d}\ell_{i,j}$ proves~\eqref{eq:geomcount}.

\subsection{The volume bound for a general boundary patch}\label{app:dual}
With the notation of Section~\ref{subsec:single-range}, fix $k\in\Z\setminus\{0\}$. By~\eqref{eq:large-normal}, if~\eqref{eq:strip} fails on $I\in\mathcal I_j$ at some height $u\le h<2u$ with $|Z_i|\le rh^{w_i}$ for all $i$, then $R^j\le C_0'M$ for some fixed $C_0'\ge1$. Put
\[
 m=1+\lceil\log_R(C_0'M)\rceil,
\]
so that $m\ge j+1$ for every such $j$ and $R^m\le R^2 C_0'M$. For each $J\in\mathcal I_m$ with center $z_J$, fix $\eta_J\in\partial f(z_J)$. Since $m\ge j+1$, the subrectangles $J\in\mathcal I_m$ of $I$ have half-widths
\[
 \ell_{i,m}\le2R^{-1-w_{d-1}}\ell_{i,j}\le\ell_{i,j}/(C_d R)
\]
for $R_1$ sufficiently large. As in the proof of~\eqref{eq:inner-box}, Lemma~\ref{lem:rel-boundary} gives some $J\in\mathcal I_m$ contained in $E_h(Z,k,I)$. Since~\eqref{eq:inner-box} holds for every supporting slope at $z_J$, we may use the fixed $\eta_J$ to obtain
\[
 |Z\cdot\Psi(z_J)-k|\le2d\omega,\qquad
 |Z_i+Z_d\eta_{J,i}|\le 4d\omega/\ell_{i,m}
 \ll_R \omega M^{1+w_i}\qquad(i<d).
\]
Since $\mathcal I_m$ is finite, the union of the closed sets defined by these inequalities is closed and hence contains $\mathcal Z_k$. Enlarging each set by $[-C\omega,C\omega]^d$ changes only the constants, since $\Psi$ and the supporting slopes are uniformly bounded. For each $J$ the map
\[
 Z\longmapsto\bigl(Z\cdot\Psi(z_J),\, Z'+Z_d\eta_J\bigr)
\]
has absolute determinant $f(z_J)-\eta_J\cdot z_J\ge k_-/2$ by~\eqref{eq:support}. Since $\sum_{i<d}(1+w_i)=d-w_d$, each enlarged set has volume $O_{R,C}(\omega^d M^{d-w_d})$. Summing over the $\#\mathcal I_m\ll_R M^{d-w_d}$ choices of $J$ gives~\eqref{eq:Z-volume}.

\end{document}